\documentclass[11pt,letter paper,twoside,final]{article}
\usepackage[english]{babel}
\usepackage{amsfonts}
\usepackage[utf8]{inputenc}
\usepackage{amssymb,amsmath,amsthm}
\usepackage{enumitem}
\usepackage{csquotes}
\usepackage{tikz}

\usepackage{float}
\usepackage{verbatim}
\usepackage{booktabs}
\usepackage{array}
\newcolumntype{C}[1]{>{\centering\arraybackslash}m{#1}}
\usepackage{adjustbox}
\usepackage[backref=true, maxcitenames=3, maxbibnames=100, backend=biber]{biblatex}  
\usepackage[pdftex]{hyperref}
\usepackage[inner=2.8cm, outer= 2.8cm, top=2.8cm, bottom=2.8cm]{geometry}

\hypersetup{colorlinks, citecolor=black, filecolor=black, linkcolor=black, urlcolor=black}

\AtEveryBibitem{%
  \clearfield{url}%
  \clearfield{urldate}%
  \clearfield{doi}%
  \clearfield{isbn}%
  \clearfield{issn}%
  \clearfield{note}%
  \clearfield{eprint}%
  \clearfield{mrnumber}%
  \clearfield{mrclass}%
  \clearfield{mrreviewer}%
  \clearlist{location}%
}
\DeclareFieldFormat[article]{title}{#1}
\renewbibmacro{in:}{}

\hypersetup{colorlinks, citecolor=black, filecolor=black, linkcolor=black, urlcolor=black, pdftex}
\theoremstyle{definition} 
\newtheorem{theorem}{Theorem}[section]
\newtheorem{lemma}[theorem]{Lemma}
\newtheorem{corollary}[theorem]{Corollary}

\newtheorem{proposition}[theorem]{Proposition}
\newtheorem{problem}[theorem]{Problem}
\newtheorem{notation}[theorem]{Notation}
\newtheorem{remark}[theorem]{Remark}

\newcommand{\Cay}{\mathrm{Cay}}

\newcommand{\Aut}{\mathrm{Aut}}

\newcommand{\lcm}{\mathrm{lcm}}

\def \CC {\mathbb {C}}
\def \ZZ {\mathbb {Z}}

\newcommand{\modulo}[3]{#1 \equiv #2 \: (\textrm{mod }#3)}
\newcommand{\notmodulo}[3]{#1 \not\equiv #2 \: (\textrm{mod }#3)}

\begin{document}

\begin{center}
\Large{\textbf{Self-reverse distance magic labelings of tetravalent graphs}} \\ [+4ex]
Ksenija Rozman\\ [+2ex]
{\it \small
Institute of Mathematics, Physics and Mechanics, Ljubljana, Slovenia\\
University of Primorska, FAMNIT, Koper, Slovenia\\
}
\end{center}

\begingroup
\renewcommand{\thefootnote}{}
\footnotetext{Email address: ksenija.rozman@pef.uni-lj.si}
\endgroup

\hrule

\begin{abstract}
A regular graph of order~\(n\) is distance magic if it admits a bijection from its vertex set to the set \(\{1-n,3-n,\ldots,n-1\}\), called a distance magic labeling, such that the sum of the labels of the neighbors of every vertex is zero. Such a labeling is self-reverse if the permutation mapping each vertex to the vertex with the opposite label is an automorphism. We prove that every distance magic direct product of two cycles and every connected tetravalent distance magic circulant admits a self-reverse distance magic labeling. We also investigate the four families of edge-transitive Rose window graphs. We classify the distance magic graphs in three of these families and show that each of them admits a self-reverse distance magic labeling. For the remaining family, we obtain a necessary condition for the existence of a distance magic labeling.

\end{abstract}

\hrule

\begin{quotation}

\end{quotation} 

\section{Introduction}

A \emph{distance magic labeling} of a graph of order~\(n\), in the classical sense, is a bijection from its vertex set to the set \(\{1,\ldots,n\}\) such that the sum of the labels of the neighbors of a vertex is independent of the vertex. A graph admitting such a labeling is called \emph{distance magic}. For regular graphs, we use an equivalent definition where the label set is
\(\{1-n,3-n,\ldots,n-1\}\) and we require that the sum of the labels of the neighbors is always zero. In the present paper we focus on tetravalent graphs and we use this convention throughout. 

The problem of determining which tetravalent graphs admit distance magic labelings has been studied to some extent in general (see, for instance \cite{KFK12} and~\cite{RS25}), but also for various specific families of graphs. For example, among vertex-transitive tetravalent graphs complete classifications of the distance magic members are known for direct products of two cycles~\cite{ACPT15}, connected circulants~\cite{CF16,MS21} and Cartesian products of two cycles~\cite{RS24}. These results settle the classification question within these families, but do not consider the question about some additional properties that their distance magic labelings may possess.

One such interesting property is self-reversibility, introduced in~\cite{KRS26}. Given a distance magic labeling, there is a unique permutation mapping each vertex~\(v\) to the unique vertex carrying the opposite label of the label of~\(v\). The labeling is called \emph{self-reverse} if the resulting permutation is an automorphism of the graph. This additional requirement is not automatic. Indeed, it was pointed out in~\cite{KRS26} that there are infinitely many regular distance magic graphs admitting no self-reverse distance magic labeling, as well as infinitely many graphs admitting both self-reverse and non-self-reverse distance magic labelings. It is therefore natural to investigate self-reversibility in families for which the existence of distance magic labelings is already understood.

In the present paper, we focus on certain families of tetravalent graphs with high degree of symmetry. In particular, we consider direct products of two cycles, tetravalent circulants and edge-transitive Rose window graphs. Our first aim is to prove that every distance magic direct product of two cycles and every connected tetravalent distance magic circulant admits a self-reverse distance magic labeling, thereby proving the existence assertions announced in~\cite{KRS26}. For direct products of two cycles we construct a self-reverse distance magic labeling of a connected component whose induced signed bipartition is balanced (see Section~\ref{sec:preliminaries} for definitions). We also establish a sufficient condition for combining distance magic labelings of connected components in a disconnected regular graph and show under what conditions self-reversibility is preserved. 
For connected tetravalent circulants our main construction concerns the non-wreath distance magic graphs \(\Cay(\ZZ_n;\{\pm1,\pm c\})\) with \(c\) odd. These graphs admit both self-reverse and non-self-reverse distance magic labelings. In contrast, when \(c\) is even, every distance magic labeling of \(\Cay(\ZZ_n;\{\pm1,\pm c\})\) is self-reverse. 

The motivation for studying the distance magic property of (edge-transitive) Rose window graphs is as follows. It turns out that many of the known distance magic tetravalent graphs are edge-transitive. Wreath graphs, known as the simplest examples of tetravalent distance magic graphs, are edge-transitive and are also Rose window graphs. Moreover, all distance magic direct products of two cycles (not necessarily connected) are edge-transitive. Finally, ``half" of distance magic Cartesian products of cycles  are edge-transitive (see Subsection~\ref{sec:cartesian}), and ``half" of distance magic circulants are edge-transitive (those that are wreath graphs and those with odd \(c\)). Our second aim is thus to investigate the existence of distance magic labelings of edge-transitive Rose window graphs. Rose window graphs were introduced by Wilson in~\cite{Wilson08}. He described four families of edge-transitive Rose window graphs and conjectured that they exhaust all such graphs. That this is indeed the case was subsequently proved in~\cite{KKM10}. Applying the character description of eigenspaces from~\cite{KMMM15} we obtain necessary conditions for an edge-transitive Rose window graph to be distance magic. Explicit labeling constructions show that these conditions are sufficient in the cases covered by our classification.
More precisely, we classify the distance magic graphs in three of the four edge-transitive families and show that every distance magic graph in these three families admits a self-reverse distance magic labeling. For the remaining family, we obtain only a necessary condition, show that the smallest graph satisfying it is in fact not distance magic and leave the existence problem open for the other graphs satisfying this condition. The conclusions are collected in Theorem~\ref{theorem:RWfamilies}. The wreath graphs, which occur in several of the families considered in this paper, are covered by Proposition~\ref{prop:wreath-SRDM} (but see also~\cite{KRS26}).

The paper is organized as follows. In Section~\ref{sec:preliminaries}, we introduce the notation and recall the results needed later, including the known results on wreath graphs and Cartesian products of cycles. We then consider direct products of cycles and tetravalent circulants in Sections~\ref{sec:direct} and~\ref{sec:circulants}, respectively. Finally, in Section~\ref{sec:rosewindow} we apply the character description of eigenspaces to the four families of edge-transitive Rose window graphs and investigate the existence of self-reverse distance magic labelings of these graphs.

\section{Preliminaries} \label{sec:preliminaries}

All graphs considered in this paper are finite, simple and undirected, but need not be connected. We write \(V(\Gamma)\) for the vertex set of a graph \(\Gamma\) and we use \(u\sim v\) to denote adjacency. The neighborhood of a vertex \(v\) is denoted by~\(\Gamma(v)\). For \(U\subseteq V(\Gamma)\), the induced subgraph of~\(\Gamma\) on~\(U\) is denoted by \(\Gamma[U]\). The automorphism group of \(\Gamma\) is denoted by \(\Aut(\Gamma)\). A graph is \emph{vertex-transitive} or \emph{edge-transitive} if \(\Aut(\Gamma)\) acts transitively on its vertices or edges, respectively.

For a positive integer \(n\), we write \(\ZZ_n\) for the additive group of integers modulo~\(n\). Subscripts indexed by~\(\ZZ_n\) are computed modulo~\(n\). If~\(G\) is a finite abelian group, written additively, and \(S\subseteq G\setminus\{0\}\) satisfies \(S=-S\), then the \emph{Cayley graph} \(\Cay(G;S)\) is the graph with vertex set~\(G\) in which \(x\sim y\) if and only if \(y-x\in S\). It is connected if and only if \(S\) generates~\(G\). A Cayley graph of a cyclic group is called a \emph{circulant}. 

For a positive integer~\(n\) and \(0\le k<n\), let \(\chi_k\) denote the irreducible character of~\(\ZZ_n\) given by \(\chi_k(x)=e^{2\pi\imath kx/n}\), where \(x\in\ZZ_n\). If \(S\subseteq\ZZ_n\), we write \(\chi_k(S)=\sum_{s\in S}\chi_k(-s)\). If \(S=-S\), this is equal to \(\sum_{s\in S}\chi_k(s)\). It is well known (but see~\cite{Godsil93}) that the eigenvalues of \(\Cay(\ZZ_n;S)\) are precisely \(\chi_k(S)\), \(0\le k<n\), and the vector \((\chi_k(0),\chi_k(1),\ldots,\chi_k(n-1))\) is an eigenvector corresponding to the eigenvalue~\(\chi_k(S)\).

We denote the cycle of length \(n\ge3\) by~\(C_n\). For graphs \(\Gamma_1\) and~\(\Gamma_2\), the \emph{direct product} \(\Gamma_1\times \Gamma_2\) and the \emph{Cartesian product} \(\Gamma_1\square \Gamma_2\) both have vertex set \(V(\Gamma_1)\times V(\Gamma_2)\). In the direct product, \((u_1,u_2)\sim(v_1,v_2)\) if and only if \(u_1\sim v_1\) and \(u_2\sim v_2\). In the Cartesian product, \((u_1,u_2)\sim(v_1,v_2)\) if and only if either \(u_1=v_1\) and \(u_2\sim v_2\), or \(u_2=v_2\) and \(u_1\sim v_1\). 

Let \(\Gamma\) be a graph and let \(\ell\colon V(\Gamma)\to\ZZ\) be a labeling. We say that \(\ell\) satisfies the \emph{local condition} at \(v\in V(\Gamma)\) if \(\sum_{u\in\Gamma(v)}\ell(u)=0\). Equivalently, we say that the local condition with respect to \(\ell\) holds at~\(v\).
For a positive integer \(n\), let \(\mathcal I_n=\{1-n,3-n,\ldots,n-1\}\) be the set of size~\(n\) consisting of every other integer from \(1-n\) to \(n-1\). If \(\Gamma\) is a regular graph of order~\(n\), a bijection \(\ell\colon V(\Gamma)\to\mathcal I_n\) is a \emph{distance magic labeling} if it satisfies the local condition at all vertices. Following~\cite{KRS26}, such a distance magic labeling \(\ell\) is \emph{self-reverse} if the involutory permutation \(\tau\) satisfying \(\ell(\tau(v))=-\ell(v)\) for each vertex \(v\) is an automorphism of~\(\Gamma\). Notice that \(\mathcal I_n\) consists of odd integers when \(n\) is even, and of even integers, including zero, when \(n\) is odd. Therefore, \(\tau\) has no fixed vertices when \(n\) is even, and fixes precisely the vertex labeled zero when \(n\) is odd.

Following the terminology of~\cite{KRS26}, for a graph~\(\Gamma\) we call a bipartition \(\{A,B\}\) of its vertex set \emph{balanced} if every vertex has equally many neighbors in \(A\) and in~\(B\). We mention that for regular graphs, this is the \(2\)-partition introduced in~\cite{CN17}. If \(\Gamma\) is a regular graph and \(\ell\) is a distance magic labeling of~\(\Gamma\), we call the bipartition \(\{A,B\}\) with \(A=\{x:\ell(x)\ge 0\}\) and \(B=\{x:\ell(x)<0\}\) the \emph{signed bipartition} induced by~\(\ell\). Observe that if a distance magic labeling of a regular graph~\(\Gamma\) induces a balanced signed bipartition \(\{A,B\}\), then double counting gives \(|A|=|B|\) and consequently~\(\Gamma\) has even order. In particular, no vertex carries label~\(0\).

The adjacency matrix of a graph \(\Gamma\) is denoted by \(A(\Gamma)\), and \(\Gamma\) is \emph{singular} if \(0\) is an eigenvalue of \(A(\Gamma)\). Identifying a labeling with its vector of labels, the local condition holds at each vertex if and only if this vector belongs to the kernel \(\ker A(\Gamma)\). The following observation relates this condition to the existence of a distance magic labeling. The subsequent corollary provides a useful exclusion criterion for a computational search.

\begin{lemma}[\cite{MS21}, Lemma 2.1]\label{lemma:zero}
Let \(\Gamma\) be a regular graph of order \(n\geq2\) and even valency. Then \(\Gamma\) is distance magic if and only if \(0\) is an eigenvalue of~\(\Gamma\) admitting an eigenvector whose entries, in some order, are \( 1-n, 3-n, \ldots, n-1\). In particular, a regular distance magic graph is singular and admits a \(0\)-eigenvector with pairwise distinct entries. 
\end{lemma}

\begin{corollary}[\cite{RS25}, Corollary~3.2]
\label{cor:kernel-collision}
Let \(\Gamma\) be a regular singular graph of even valency and order~\(n\). Let \(\mathcal B\) be a basis of the \(0\)-eigenspace. If there exist integers \(i,j\) with \(1\le i<j\le n\) such that the \(i\)-th coordinate of~\(b\) is equal to the \(j\)-th coordinate of~\(b\) for all \(b\in\mathcal B\), then \(\Gamma\) is not distance magic.
\end{corollary}

In the present paper, we construct several self-reverse distance magic labelings. A natural way to do this is to first find a suitable involutory automorphism and then to define a bijective labeling in such a way that this involutory automorphism swaps the vertices with opposite labels. To prove that this labeling is distance magic, we have to verify that the local condition holds at each vertex. The following simple observation will allow us to restrict this verification to only half of the vertices (all graphs will be of even order). For ease of reference, we state it as~a~lemma.

\begin{lemma}\label{lemma:opposite-weights}
Let \(\Gamma\) be a graph, let \(\ell\colon V(\Gamma)\to\ZZ\) and let \(\tau\) be an involutory automorphism of~\(\Gamma\) satisfying \(\ell(\tau(v))=-\ell(v)\) for all \(v\in V(\Gamma)\). Then, for each \(v\in V(\Gamma)\) we have that
\[ \sum_{u\in \Gamma(\tau(v))}\ell(u) = -\sum_{u\in \Gamma(v)}\ell(u). \]
Consequently, to prove that the local condition holds for each vertex, it suffices to verify it for one representative of each orbit of~\(\tau\).
\end{lemma}

\subsection{Wreath graphs}\label{subsec:wr}

Wreath graphs occur as special cases in several of the families considered in this paper. Since their distance magic labelings and self-reverse distance magic labelings have already been studied~\cite{KRS26}, we collect the relevant results here and refer to them in the subsequent sections. Recall that for \(n\ge3\), the wreath graph \(W(n)\) is the tetravalent graph of order~\(2n\) with vertex set \( \{x_i:i\in\ZZ_n\}\cup\{y_i:i\in\ZZ_n\},\) where letting \(\Gamma=W(n)\), \( \Gamma(x_i)=\Gamma(y_i)=\{x_{i-1},y_{i-1},x_{i+1},y_{i+1}\}\) for all \(i \in \ZZ_n\). 

\begin{proposition}{\cite[Proposition~4.2]{KRS26}}
\label{prop:wreath-SRDM}
Let \(n\ge3\). Then the wreath graph \(W(n)\) admits a self-reverse distance magic labeling. If \(4\nmid n\) or \(n=4\), then every distance magic labeling of \(W(n)\) is self-reverse. If \(4\mid n\) and \(n\ge8\), then \(W(n)\) admits both self-reverse and non-self-reverse distance magic labelings.
\end{proposition}

We record where wreath graphs occur in the families considered in this paper. For direct products of two cycles, \(C_4\times C_n\) is isomorphic to \(W(2n)\) if \(n\) is odd, or it consists of two components, each of which is isomorphic to ~\(W(n)\), if \(n\) is even. Indeed, the pairs \(\{(i,j),(i+2,j)\}\), with \(i\in\{0,1\}\) and \(j\in\ZZ_n\), consist of vertices with identical neighborhoods from which the claim follows easily. It is easy to see that every disjoint union of wreath graphs admits a self-reverse distance magic labeling.
For circulants, we have \(W(n)\cong \Cay(\ZZ_{2n};\{\pm1,\pm(n-1)\}).\) Here, for all \(i \in \ZZ_{2n}\), the vertices \(i\) and \(i+n\) (computed modulo~\(2n\)), share the same neighbors. 
Finally, the first of the four families of edge-transitive Rose window graphs, the ones of the form \(R_n(2,1)\) (see Section~\ref{sec:rosewindow}), consists precisely of the wreath graphs~\(W(n)\). Some wreath graphs are also members of the fourth family of edge-transitive Rose window graphs, the ones of the form \(R_{2m}(2b,r)\), if we put \(r=1\) and \(b=1\). With the notation for Rose window graphs used in Section~\ref{sec:rosewindow}, the corresponding pairs with identical neighborhoods are \(\{u_i,v_{i-1}\}\), as observed in~\cite{Wilson08}.

\subsection{Cartesian products of two cycles}
\label{sec:cartesian}

For completeness, we also consider Cartesian products of two cycles. Let \(n\ge m\ge3\), and write
\[ \Gamma=C_m\square C_n =\Cay\bigl(\ZZ_m\times\ZZ_n; \{\pm(1,0),\pm(0,1)\}\bigr). \]
The conditions under which \(\Gamma\) is distance magic were determined in~\cite{RS24}, where all its distance magic labelings
were also characterized. As observed in~\cite[Section~7]{KRS26}, every such labeling is self-reverse. This follows directly from~\cite[Corollaries~2.3 and~2.4]{RS24}. Indeed, if \(n=2m\) with \(m\) odd, every distance magic labeling \(\ell\) satisfies \(\ell((i,j+m))=-\ell((i,j))\), while if \(n=m\) with \(\modulo{m}{2}{4}\), every distance magic labeling \(\ell\) satisfies \(\ell((i+m/2,j+m/2))=-\ell((i,j))\). In each case, the corresponding permutation is an involutory automorphism of \(\Gamma\), so \(\ell\) is self-reverse. We summarize these results in the following proposition.

\begin{proposition}[\cite{RS24}]
\label{thm:cartesian-SRDM}
Let \(n\ge m\ge3\). Then \(C_m\square C_n\) is distance magic if and only if \(n=2m\) with \(m\) odd or \(n=m\) with \(\modulo{m}{2}{4}\). Moreover, every distance magic labeling of \(C_m\square C_n\) is self-reverse.
\end{proposition}

\section{Direct products of two cycles}
\label{sec:direct}

Let \(m,n\ge3\) and consider the direct product \(\Gamma=C_m\times C_n \) of two cycles. Anholcer, Cichacz, Peterin and Tepeh determined which of these graphs are distance magic~\cite{ACPT15}. They proved that \(\Gamma\) is distance magic if and only if \(m=4\), \(n=4\), or \(m\) and~\(n\) are both divisible by~\(4\). Thus, the existence of distance magic labelings within this family is already completely understood. In this section we show that all of them admit self-reverse distance magic labelings. The cases in which one of \(m,n\) equals~\(4\) are covered by the results on wreath graphs mentioned in Subsection~\ref{subsec:wr}. We therefore focus on the remaining case in which \(m,n>4\) and both are divisible by~\(4\). In this case, \(\Gamma\) has exactly two isomorphic connected components. However, it is easy to verify that for \(m,n>4\) divisible by \(4\), the labeling constructed in the proof of~\cite[Theorem~3.2]{ACPT15} is not self-reverse. For example, using their notation where \((i,j) \in V(\Gamma)\) is denoted by~\(v_{i,j}\), but replacing their labels (which are integers from \(1\) to \(mn\)) with the labels according to our convention, we have \(v_{0,1}\sim v_{1,2}\), \(\ell(v_{0,1}) = -\ell(v_{0,n-1})\) and \(\ell(v_{1,2}) = -\ell(v_{1,n-4})\) but \(v_{0,n-1}\not\sim v_{1,n-4}\). Our aim is to strengthen the result from~\cite{ACPT15} by providing a self-reverse distance magic labeling of a connected component and of the whole graph~\(\Gamma\). 

Before constructing a labeling of one component, we consider how distance magic labelings of connected components of regular graphs can be combined to obtain a labeling of the whole graph. In~\cite[Lemma~2.1]{CN17}, the authors proved that if a regular distance magic graph admits a balanced bipartition, then the disjoint union of any number of its copies is distance magic. Our next proposition allows components of different orders under the assumption that all but possibly one of the chosen labelings give rise to balanced signed bipartitions.

\begin{proposition}\label{prop:DM-union}
Let \(m > 1\) be any integer and \(r>1\) an even integer. Let \(\Gamma\) be an \(r\)-regular graph with connected components \(\Gamma_1,\ldots,\Gamma_m\). Suppose that for each \(i \in \{1,\ldots,m\}\), \(\Gamma_i\) admits a distance magic labeling \(\ell_i\), and that at least \(m-1\) of these labelings induce balanced signed bipartitions. Then \(\Gamma\) is distance magic.
\end{proposition}

\begin{proof}
Denote the orders of \(\Gamma_1,\ldots,\Gamma_m\) by \(n_1,\ldots,n_m\), respectively. Without loss of generality, we may assume that for each \(i\) with \(2\le i\le m\), the signed bipartition \(\{A_i,B_i\}\) with \(A_i=\{x\in V(\Gamma_i):\ell_i(x)\ge0\}\) and \(B_i=\{x\in V(\Gamma_i):\ell_i(x)<0\}\) is balanced (recall that for \(2 \le i \le m\), \(n_i\) is even so none of the labels of \(\ell_i\) is zero).

Let \(N\) be the order of~\(\Gamma\) and for each \(i\) with \(2 \le i \le m\), set \( s_i=\sum_{j=1}^{i-1}n_j.\) Define \(\ell\colon V(\Gamma)\to\mathcal I_N\) by
\begin{equation} \label{eq:DP1}
\ell(x)=
\begin{cases}
\ell_1(x),&x\in V(\Gamma_1),\\
\ell_i(x)+s_i,&x\in A_i,\quad 2\le i\le m,\\
\ell_i(x)-s_i,&x\in B_i,\quad 2\le i\le m.
\end{cases}
\end{equation}
Then the vertices of~\(\Gamma_1\) receive precisely the labels from \(\mathcal I_{n_1}\). For \(i\ge2\), the labels \(\ell_i(x)\), \(x \in V(\Gamma_i)\), are odd, and so the set of labels assigned to the vertices of~\(\Gamma_i\) is
\[
\{\pm(s_i+1),\pm(s_i+3),\ldots,\pm(s_i+n_i-1)\}
=\mathcal I_{s_i+n_i}\setminus\mathcal I_{s_i}.
\]
Since \(n_2,\ldots,n_m\) are even, the set of labels of~\(\Gamma\) is precisely the set~\(\mathcal I_N\). Thus \(\ell\) is a bijection.

The local conditions at vertices of \(\Gamma_1\) are unchanged.
For \(x\in V(\Gamma_i)\), where \(i\ge2\), we have
\[\sum_{y \in \Gamma_i(x)}\ell(y)=
\sum_{y \in \Gamma_i(x)}\ell_i(y) +s_i\bigl( |\Gamma_i(x)\cap A_i| - |\Gamma_i(x)\cap B_i| \bigr)=0.\]
Consequently, \(\ell\) is a distance magic labeling of \(\Gamma\).
\end{proof}

\begin{corollary}\label{cor:SRDM-union}
Let \(N,m > 1\) be any integers and let \(r>1\) be an even integer. Let \(\Gamma\) be an \(r\)-regular graph of order~\(N\) with connected components \(\Gamma_1,\ldots,\Gamma_m\) of orders \(n_1,\ldots,n_m\), respectively. Suppose that each \(\Gamma_i\) admits a self-reverse distance magic labeling \(\ell_i\) and suppose that (after reordering if necessary) \(\ell_2, \; \ell_3, \ldots, \ell_m\) induce balanced signed bipartitions. For each~\(i\) with \(2 \le i \le m\), set \(A_i=\{x\in V(\Gamma_i):\ell_i(x)>0\}\), \(B_i=\{x\in V(\Gamma_i):\ell_i(x)<0\}\) and \( s_i=\sum_{j=1}^{i-1}n_j\). Then the mapping \(\ell \colon V(\Gamma) \rightarrow \mathcal{I}_N\), defined as in~\eqref{eq:DP1}, is a self-reverse distance magic labeling of~\(\Gamma\).
\end{corollary}

\begin{proof}
For each \(i \in \{1,\ldots,m\}\), let \(\tau_i\in\Aut(\Gamma_i)\) satisfy \( \ell_i(\tau_i(x))=-\ell_i(x)\) for all \(x \in V(\Gamma_i)\). Define \(\tau\in\Aut(\Gamma)\) such that the restriction of~\(\tau\) to \(\Gamma_i\) is~\(\tau_i\). On~\(\Gamma_1\) we have \(\ell=\ell_1\). For~\(i \ge 2\), the automorphism~\(\tau_i\) interchanges \(A_i\) and \(B_i\), so \(\ell(\tau(x))=-\ell(x)\) for all \(x \in V(\Gamma)\). Thus, \(\ell\) is self-reverse.
\end{proof}

We now return to direct products of two cycles. Let
\[\Gamma=C_m\times C_n =\Cay\bigl(\ZZ_m\times\ZZ_n; \{\pm(1,1),\pm(1,-1)\}\bigr).\]
Recall that it remains to consider the cases where \(m,n >4\) and both of them are divisible by~\(4\). In this case~\(\Gamma\) has exactly two isomorphic connected components induced on \(V_1\) and~\(V_2\), where
\[ V_1=\{(i,j):\modulo{i+j}{0}{2}\,\}\quad {\rm and} \quad V_2=\{(i,j):\modulo{i+j}{1}{2}\,\}. \]
The component \(\Gamma_1=\Gamma[V_1]\) is itself a Cayley graph of the subgroup~\(V_1\), and the translation \(\rho \colon \Gamma[V_1] \to \Gamma[V_2]\) defined by \(\rho((i,j))=(i,j+1)\) for all \((i,j) \in V_1\), is an isomorphism.
Suppose that \(\Gamma[V_1]\) admits a self-reverse distance magic labeling \(\ell\colon V_1\to\mathcal I_{mn/2}\) such that the signed bipartition of~\(V_1\) induced by~\(\ell\) is balanced. Applying~\(\rho\) to the labeled vertices gives a labeling with the same properties on~\(\Gamma[V_2]\). Then, by Corollary~\ref{cor:SRDM-union}, \(\Gamma\) admits a self-reverse distance magic labeling. We now construct the required labeling of the component \(\Gamma[V_1]\). For a vertex \((i,j)\) we abbreviate \(\ell((i,j))\) by \(\ell_{i,j}\).

\begin{proposition}\label{prop:DP}
Let \(m,n \ge 4\) be integers divisible by~\(4\) and let \(\Gamma\) be the component of \(C_m\times C_n\) induced on \( V=\{(i,j)\in\ZZ_m\times\ZZ_n: \modulo{i+j}{0}{2}\}\). Let \(N=mn/2\) and define the labeling \(\ell\colon V\to\mathcal I_N\) as follows. For each \((i,j)\in V\) with \(0\le i < m\) and \(0\le j<n/2\), set \(\varepsilon_{i,j}=(-1)^{(i+j)/2+1}\) and let
\begin{equation}\label{eq:DP2}
\ell_{i,j}=
\begin{cases}
\varepsilon_{i,j}(N-jm-i-1),&i,j\text{ even},\\
\varepsilon_{i,j}(N-(j+1)m+i),&i,j\text{ odd}.
\end{cases}
\end{equation}
Moreover, for each \((i,j) \in V\) with \(0\le i < m\) and \(0\le j<n/2\), set \(\ell_{m-1-i,n-1-j}=-\ell_{i,j}\). Then \(\ell\) is a self-reverse distance magic labeling of~\(\Gamma\), and the signed bipartition induced by~\(\ell\) is balanced.
\end{proposition}

\begin{proof}
Let~\(\tau : V \rightarrow V\) be the mapping defined by \(\tau((i,j))=(m-1-i,n-1-j)\). Clearly,~\(\tau\) is an involutory automorphism of~\(\Gamma\) and it interchanges the vertices with \(0\le j<n/2\) and those with \(n/2\le j<n\). Note that the smallest and the largest absolute values of \(\ell_{i,j}\) with \(0\le j<n/2\) are \(|\ell_{1,n/2-1}|=1\) and \(|\ell_{0,0}|=N-1\), respectively. Since all these labels are odd, they belong to~\(\mathcal I_N\).

To see that \(\ell\) is a bijection, observe first that \(\ell_{i,j}/\varepsilon_{i,j}>0\) whenever \(0\le j<n/2\). For \(0\le t<n/4\), let \(S_t\) be the set of absolute values of the labels in~\eqref{eq:DP2} corresponding to \(j=2t\) and \(j=2t+1\). Then
\[S_t=\{N-2tm-i-1 \colon 0\le i<m,\ i\text{ even}\} \cup \{N-(2t+2)m+i \colon 0\le i<m,\ i\text{ odd}\}.\]
The two sets comprising~\(S_t\) are disjoint, and the entries within each of them occur without repetition. This shows that 
\[S_t=\{N-(2t+2)m+1,\;N-(2t+2)m+3,\;\ldots,\;N-2tm-1\} \quad \textrm{and} \quad |S_t|=m.\]
Thus, \(S_t\) consists of the~\(m\) consecutive odd integers from \(N-(2t+2)m+1\) to \(N-2tm-1\), and so the sets~\(S_t\), when~\(t\) runs through \(\{0,\ldots,n/4-1\}\), partition \(\{1,3,\ldots,N-1\}\). Hence the labels of the vertices \((i,j)\in V\) with \(0\le j<n/2\) have pairwise distinct absolute values. Since \(\ell(\tau((i,j)))=-\ell_{i,j}\), each element of~\(\mathcal I_N\) appears exactly once. Thus, \(\ell\) is a bijection.

We now prove that the local condition holds at each \((i,j)\in V\). Since \(\ell(\tau((i,j)))=-\ell_{i,j}\), Lemma~\ref{lemma:opposite-weights} implies that it suffices to verify the local condition at vertices \((i,j)\in V\) with \(0\le j<n/2\). For each such~\((i,j)\) define
\[ S_1(i,j)=\ell_{i+1,j+1}+\ell_{i-1,j+1} \quad \textrm{and} \quad
S_2(i,j)=\ell_{i+1,j-1}+\ell_{i-1,j-1}.\]
It therefore suffices to show that \(S_1(i,j)+S_2(i,j)=0\) for all \((i,j)\in V\) with \(0\le j<n/2\). Suppose first that \(0<i<m-1\) and \(0<j<n/2-1\) and recall that \(\varepsilon_{i,j}=(-1)^{(i+j)/2+1}\). If \(i,j\) are even, then~\eqref{eq:DP2} implies 
\[
\begin{aligned}
S_1(i,j) &=\varepsilon_{i,j}\bigl(-(N-(j+2)m+i+1)+(N-(j+2)m+i-1)\bigr)=-2\varepsilon_{i,j},\\
S_2(i,j) &=\varepsilon_{i,j}\bigl((N-jm+i+1)-(N-jm+i-1)\bigr)=2\varepsilon_{i,j}.
\end{aligned}
\]
If \(i,j\) are odd, we similarly obtain \[
\begin{aligned}
S_1(i,j) &=\varepsilon_{i,j}\bigl(-(N-(j+1)m-i-2)+(N-(j+1)m-i)\bigr)=2\varepsilon_{i,j},\\
S_2(i,j) &=\varepsilon_{i,j}\bigl((N-(j-1)m-i-2)-(N-(j-1)m-i)\bigr)=-2\varepsilon_{i,j}.
\end{aligned}
\]
Suppose next that \(j=0\) and \(0 < i < m-1\). Then \(S_1(i,0)=-2\varepsilon_{i,0}\), and since \(\ell_{i+1,n-1}=-\ell_{m-i-2,0}\) and \( \ell_{i-1,n-1}=-\ell_{m-i,0}\), we can verify that \(S_2(i,0)=2\varepsilon_{i,0}\).
Similarly, if \(j=n/2-1\) and \(0 < i < m-1\), then \(S_2(i,n/2-1)=-2\varepsilon_{i,n/2-1}\), and we use \(\ell_{i+1,n/2}=-\ell_{m-i-2,n/2-1}\) and \(\ell_{i-1,n/2}=-\ell_{m-i,n/2-1}\) to obtain \(S_1(i,n/2-1)=2\varepsilon_{i,n/2-1}\).
The remaining cases are computed similarly and we collect them below. 
\begin{center}
\footnotesize
\setlength{\tabcolsep}{10pt}
\setlength{\extrarowheight}{-1pt}
\begin{tabular}{c|c|c|c}
\(j\) & \(i\) & \(S_1(i,j)/\varepsilon_{i,j}\) & \(S_2(i,j)/\varepsilon_{i,j}\)\\ \hline
\(0<j<n/2-1,\ j\text{ even}\) & \(i=0\) & \(m-2\) & \(2-m\)\\
\(0<j<n/2-1,\ j\text{ odd}\) & \(i=m-1\) & \(2-m\) & \(m-2\)\\ \hline
\(j=0\) & \(i=0\) & \(m-2\) & \(2-m\)\\
\(j=n/2-1\) & \(i=m-1\) & \(2-m\) & \(m-2\)
\end{tabular}
\end{center}
These are indeed all the remaining possibilities since \((i,j)\in V\) implies that \(i\) and \(j\) have the same parity. Thus, \(S_1(i,j)+S_2(i,j)=0\) for all \((i,j)\in V\) with \(0\le j<n/2\). Hence, by Lemma~\ref{lemma:opposite-weights}, the local condition holds at every vertex of~\(\Gamma\) and so \(\ell\) is distance magic. Since \(\tau\) is an automorphism such that \(\ell(\tau(v))=-\ell(v)\) for all \(v\in V\), \(\ell\) is self-reverse.

Finally, we show that the signed bipartition induced by~\(\ell\) is balanced. Recall that \(\ell_{i,j}\) with \(0 \le j < n/2\) has sign~\((-1)^{(i+j)/2+1}\). Let \(n/2\le j<n\). Since \(\ell_{i,j} = -\ell_{m-1-i, n-1-j}\) we compute
\[\frac{(m-1-i)+(n-1-j)}2+1 =\frac{m+n}{2}-\frac{i+j}{2}.\]
Since \(4\mid m\) and \(4\mid n\), the integer \((m+n)/2\) is even. Therefore, the sign of~\(\ell_{i,j}\) with \(n/2 \le j < n\) is \((-1)^{(i+j)/2+1}\) as well. This shows that for each vertex \((i,j) \in V\), the labels of the neighbors \((i+1,j+1)\) and \((i-1,j-1)\) of~\((i,j)\) have signs opposite to that of~\(\ell_{i,j}\), whereas the labels of \((i+1,j-1)\) and \((i-1,j+1)\) have the same sign as~\(\ell_{i,j}\). Every vertex therefore has two positively labeled and two negatively labeled neighbors, and so the signed bipartition is balanced.
\end{proof}

In order to complete our discussion in this section, it remains to consider the non-self-reverse labelings of disconnected direct products whose components are wreath graphs. In view of Proposition~\ref{prop:wreath-SRDM}, let \(n \ge 8\) be an integer divisible by~\(4\). Recall that in this case the graph \(C_4 \times C_n\) consists of two copies of \(W(n)\). The non-self-reverse labeling of such a component \(W(n)\) constructed in the proof of~\cite[Proposition~4.2]{KRS26} induces a balanced signed bipartition. Combining this labeling on one component with a self-reverse distance magic labeling on the other using Proposition~\ref{prop:DM-union}, we get a distance magic labeling of the whole graph that is clearly not self-reverse. Results from this section and comments in Subsection~\ref{subsec:wr}, together with the known classification of distance magic direct products of cycles, yield the following result.

\begin{corollary}\label{cor:DP-SRDM}
Let \(m,n\ge3\). If \(C_m\times C_n\) is distance magic, then it admits a self-reverse distance magic labeling. Moreover, if \(\modulo{m,n}{0}{4}\) and \(\max\{m,n\}>4\), then \(C_m\times C_n\) admits both self-reverse and non-self-reverse distance magic labelings.
\end{corollary}

\section{Tetravalent circulant graphs}
\label{sec:circulants}

The study of distance magic tetravalent circulants was initiated by Cichacz and Froncek in~\cite{CF16}, where they obtained a complete classification of distance magic circulants of the form \(\Cay(\ZZ_n;\{\pm1,\pm c\})\) with \(c\) odd. The classification of connected tetravalent distance magic circulants was subsequently completed by Miklavič and Šparl in~\cite{MS21}. By~\cite[Theorem~1.1]{MS21}, every such graph is isomorphic to \(\Cay(\ZZ_n;\{\pm1,\pm c\})\), where \(n\) is even and \(1<c<n/2\) satisfies the following condition. If \(c\) is even, then \(2(c^2-1)\) is an odd multiple of~\(n\) while if \(c\) is odd, then either \(c^2-1\) is an odd multiple of~\(n\) or \(n=2c+2\equiv4\pmod8\). When \(c=n/2-1\), the graph is a wreath graph, and we can use the results mentioned in Subsection~\ref{subsec:wr}. Our aim in this section is thus to determine which of the remaining, non-wreath graphs, admit self-reverse distance magic labelings, thereby establishing the existence result announced in~\cite{KRS26}. 

For the graphs \(\Cay(\ZZ_n;\{\pm1,\pm c\})\) with \(c\) even, the labeling constructed in~\cite{MS21} is already self-reverse. In fact, it turns out that every distance magic labeling of \(\Cay(\ZZ_n;\{\pm1,\pm c\})\) with \(c\) even is self-reverse. To see this, suppose that \(\Gamma=\Cay(\ZZ_n;\{\pm1,\pm c\})\) with \(c\) even is distance magic. Then \(2(c^2-1)\) is an odd multiple of~\(n\) by~\cite[Theorem~3.8]{MS21}, which also implies \(\modulo{n}{2}{4}\). By~\cite[Lemmas~3.3 and~3.4]{MS21}, the \(0\)-eigenspace of~\(\Gamma\) is spanned by the vectors \((\chi_j(0), \chi_j(1), \ldots, \chi_j(n-1))\) where \(0 \le j < n\) is an integer satisfying \( j=n(2k+1)/(2(c+1)) \) or \(j=n(2k+1)/(2(c-1))\) for some integer~\(k\). Since \(n/2\) is odd, every such integer \(j\) is odd. Consequently, \(\chi_j(x+n/2)=-\chi_j(x)\) for all such~\(j\), and thus every distance magic labeling~\(\ell\) satisfies \(\ell(x+n/2)=-\ell(x)\). Since translation by~\(n/2\) is an involutory automorphism of~\(\Gamma\), the labeling~\(\ell\) is self-reverse.

For the graphs \(\Cay(\ZZ_n;\{\pm1,\pm c\})\) with \(c\) odd, the construction in~\cite{CF16} does not always yield a self-reverse labeling. More precisely, their labeling for odd~\(c\) and \(n>2c+2\) is not self-reverse. Indeed, after transforming their labels to labels according to our definition of a distance magic labeling we get the following. If \(\modulo{c}{3}{4}\), then \(\ell(1)=1-n/2=-\ell(-c)\) and \(\ell(c+1)=n-3=-\ell(-2c-2)\). Since \(1\sim c+1\) but \(-c\not\sim-2c-2\), this labeling is not self-reverse. Now suppose that \(\modulo{c}{1}{4}\). One can apply the analogous construction, which was left to the reader in~\cite{CF16} and gets \(\ell(-1)=1-n/2=-\ell(-c)\) and \(\ell(c-1)=n-3=-\ell(2-2c)\). Since \(-1\sim c-1\) but \(-c\not\sim2-2c\), this labeling is also not self-reverse.

The main contribution of this section is an explicit self-reverse distance magic labeling for the distance magic circulants \(\Cay(\ZZ_n;\{\pm1,\pm c\})\) with odd~\(c\) and \(1<c<n/2-1\). Together with the cases already covered, this shows that every connected tetravalent distance magic circulant admits a self-reverse distance magic labeling. We observe that since \(c\) is odd and \(c^2-1\) is an odd multiple of~\(n\), it follows that \(n\) is divisible by~\(8\).

\begin{notation}\label{not:n}
Let \(n\) be a positive integer with \(\modulo{n}{0}{8}\) and let \(1<c<n/2-1\) be an odd integer such that \(c^2-1\) is an odd multiple of~\(n\). Take \(\varepsilon \in \{-1,1\}\) such that \(\modulo{c+\varepsilon}{0}{4}\) and set \(d_1= \gcd(n, c+\varepsilon)\), \(d_2= \gcd(n, c-\varepsilon)\), \(\mu=d_1+n/2\) and \(\lambda = c- \varepsilon + n/2\). 
\end{notation}

Note that \(\modulo{d_1}{0}{4}\), \(\modulo{d_2}{2}{4}\) and \(\gcd(d_1,d_2)=2\). Since \(c^2-1\) is an odd multiple of~\(n\), it follows that \(n=d_1d_2\). Moreover, \(\gcd(n,\mu)=2d_1\), \(\gcd(n,\lambda)=d_2\) and \(\gcd(n,\lambda,\mu)=2\). In particular, \(\mu\) has order \(d_2/2\) and \(\lambda\) has order~\(d_1\) in~\(\ZZ_n\). Since \(\gcd(d_2/2,d_1)=1\), each even element of \(\ZZ_n\) can be uniquely written as \(i\mu+j\lambda\), where \(0\le i<d_2/2\) and \(0\le j<d_1\).

\begin{proposition}\label{prop:circulants}
With reference to Notation~\ref{not:n}, let \(\Gamma=\Cay(\ZZ_n;\{\pm1,\pm c\})\) and let \(\ell\colon\ZZ_n\to\mathcal I_n\) be a mapping defined as follows. For each even \(x\in\ZZ_n\), let \(0\le i<d_2/2\) and \(0\le j<d_1\) be the unique integers such that \(x=i\mu+j\lambda\), and set
\[ \ell(x)=
\begin{cases}
(-1)^j\bigl(4(id_1+j)-n+1\bigr),&0\le j<d_1/2,\\
(-1)^j\bigl(4(id_1-j)-n+6d_1-3\bigr),&d_1/2\le j<d_1.
\end{cases}
\]
Additionally, for each odd \(y\in\ZZ_n\) set \(\ell(y)=-\ell(n-1-y)\). Then \(\ell\) is a self-reverse distance magic labeling of \(\Gamma\).
\end{proposition}

\begin{proof}
Define \(\tau\colon\ZZ_n\to\ZZ_n\) by \(\tau(x)=n-1-x\). Clearly, \(\tau\) is an involutory automorphism of~\(\Gamma\) and it interchanges even and odd elements. By definition, \(\ell(\tau(x))=-\ell(x)\) for all \(x\in\ZZ_n\).

We first show that~\(\ell\) is a bijection. For each \(i \in \{0,\ldots, d_2/2-1\}\) let
\begin{equation*}
S_i =\{4(id_1+j)-n+1 : 0 \le j < d_1/2\} \cup \{4(id_1-j)-n+6d_1-3 : d_1/2 \le j < d_1 \}.
\end{equation*}
The two sets comprising~\(S_i\) are disjoint and the entries within each of them occur without repetition. Moreover,
\begin{equation}\label{eq:circ2}
S_i=\{4id_1-n+1,\;4id_1-n+5,\;\ldots,\; 4(i+1)d_1-n-3\}, \qquad |S_i|=d_1.
\end{equation}
Therefore, as \(i\) runs through \(\{0,\ldots,d_2/2-1\}\), the sets \(S_i\) partition \(\{1-n,5-n,\ldots,n-3\}\). Since \(4\mid n\), all elements of this set are congruent to~\(1\) modulo~\(4\), so no two are opposite. Consequently, the labels assigned to the even elements \(x \in \ZZ_n\) have pairwise distinct absolute values. These absolute values are precisely \(\{1,3,\ldots,n-1\}\). Since the labels assigned to the odd elements are precisely the negatives of those assigned to the even elements, each element of~\(\mathcal I_n\) appears exactly once, proving that~\(\ell\) is a bijection.

Since \(\tau \in \Aut(\Gamma)\) interchanges even and odd elements, Lemma~\ref{lemma:opposite-weights} implies that it suffices to verify the local condition at each odd \(x\in\ZZ_n\). Let~\(x\) be an odd element in~\(\ZZ_n\) and write \(x+\varepsilon=i\mu+j\lambda\), where \(0\le i<d_2/2\) and \(0\le j<d_1\). Put \(t=(c+\varepsilon)/d_1\). Since \(t\,(c-\varepsilon)/d_2=(c^2-1)/n,\) both \(t\) and \((c-\varepsilon)/d_2\) are odd. Hence, in \(\ZZ_n\) we get \(t\mu=c+\varepsilon+n/2\), \(\lambda-t\mu=-2\varepsilon\) and \((d_1/2)\lambda=n/2\). The three remaining neighbors of \(x\) (besides \(x+\varepsilon\)) are therefore
\begin{equation}\label{eq:circ1}
\begin{aligned}
x-\varepsilon &= x + \varepsilon - 2\varepsilon = (i-t)\mu+(j+1)\lambda,\\
x+c &= x+ \varepsilon + c -\varepsilon = i\mu+\left(j+1+d_1/2\right)\lambda, \\
x-c &= x-\varepsilon-c+\varepsilon = (i-t)\mu+\left(j+d_1/2\right)\lambda,
\end{aligned}
\end{equation}
where the coefficients of~\(\mu\) are computed modulo~\(d_2/2\) while the coefficients of \(\lambda\) are computed modulo~\(d_1\) (recall that in \(\ZZ_n\), \(\mu d_2/2=0=\lambda d_1\)).
%
%
For \(0 \le j < d_1\), let
\[ r_j=
\begin{cases}
4j+1,&0\le j<d_1/2,\\
-4j+6d_1-3,&d_1/2\le j<d_1.
\end{cases}
\]
Then \( \ell(i\mu+j\lambda)=(-1)^j(4id_1-n+r_j)\) for all \(0 \le i < d_2/2\), \(0 \le j < d_1\). Since \(4\mid d_1\), the integer \(d_1/2\) is even. With the subscripts of \(r\) computed modulo \(d_1\), the definition gives \(r_{j+d_1/2}=4d_1-2-r_j\) for all \(0\le j<d_1\). Define \(w(x)=\ell(x+\varepsilon)+\ell(x-\varepsilon)+\ell(x+c)+\ell(x-c)\) and set \(a=4id_1-n\) and \(b=4(i-t)d_1-n\), where \(i-t\) is computed modulo~\(d_2/2\). Using \eqref{eq:circ1} and the fact that \(d_1/2\) is even, we get
\[
\begin{aligned}
w(x)
&=(-1)^j\bigl((a+r_j)-(b+r_{j+1})-(a+r_{j+1+d_1/2})+(b+r_{j+d_1/2})\bigr)\\
&=(-1)^j\bigl(r_j-r_{j+1}-r_{j+d_1/2+1}+r_{j+d_1/2}\bigr)\\
&=(-1)^j\bigl(r_j-r_{j+1}-(4d_1-2-r_{j+1})+(4d_1-2-r_j)\bigr)=0.
\end{aligned}
\]
Thus, \(w(x)=0\) for each odd \(x \in \ZZ_n\). Consequently, \(\ell\) is a distance magic labeling and since~\(\tau\) is an automorphism with \(\ell(\tau(x))=-\ell(x)\) for all \(x\in\ZZ_n\), \(\ell\) is self-reverse.
\end{proof}

\begin{corollary}\label{cor:circulants-SRDM}
Let \(\Gamma\) be a connected tetravalent distance magic circulant. Then \(\Gamma\) admits a self-reverse distance magic labeling and we can write \(\Gamma\cong\Cay(\ZZ_n;\{\pm1,\pm c\})\), where \(1<c\le n/2-1\). Moreover, if \(1<c< n/2-1\), then every distance magic labeling of~\(\Gamma\) is self-reverse when~\(c\) is even, whereas~\(\Gamma\) admits both self-reverse and non-self-reverse distance magic labelings when~\(c\) is odd.
\end{corollary}

\section{Edge-transitive Rose window graphs}
\label{sec:rosewindow}

For direct products of cycles and tetravalent circulants, the distance magic graphs have already been classified, and our task was to determine which of them admit self-reverse distance magic labelings. For Rose window graphs, on the other hand, to the best of our knowledge, no classification of distance magic examples has previously been obtained. This family therefore requires us to address both the existence of distance magic labelings and the existence of self-reverse ones.

The problem of classifying distance magic Rose window graphs was posed in~\cite[Problem~5.3]{MS21}. In~\cite[Problems~5.4 and~5.5]{MS21}, the authors also proposed the more general problems of classifying tetravalent distance magic bicirculants (a \emph{bicirculant} is a graph admitting an automorphism with exactly two vertex orbits of equal size) and tetravalent edge-transitive distance magic graphs. Here, we make a step towards the classification of distance magic Rose window graphs. As mentioned in the Introduction, many known tetravalent distance magic graphs are edge-transitive, which motivates our focus on edge-transitive Rose window graphs.

Rose window graphs were introduced by Wilson in~\cite{Wilson08}. Following his notation, the Rose window graph \(R_n(a,r)\), where \(n,a,r\) are integers with \(n\ge3\) and \(0<a,r<n\), is the graph with vertex set
\(\{u_i \colon i\in\ZZ_n\}\cup\{v_i \colon i\in\ZZ_n\}\)
and the four sets of edges:  
\[\text{rim edges} \colon\{\{u_i,u_{i+1}\} \colon i \in \ZZ_n\}, \quad
\text{hub edges} \colon \{\{v_i,v_{i+r}\} \colon i \in \ZZ_n\}, \quad \]
\[\text{in-spokes} \colon \{\{u_i,v_i\} \colon i \in \ZZ_n\} \quad \textrm{and} \quad 
\text{out-spokes} \colon \{\{v_i,u_{i+a}\} \colon i \in \ZZ_n\}, \quad\]
where all subscripts are taken modulo~\(n\). We assume in addition that \(r\ne n/2\), so that the graph is tetravalent. 

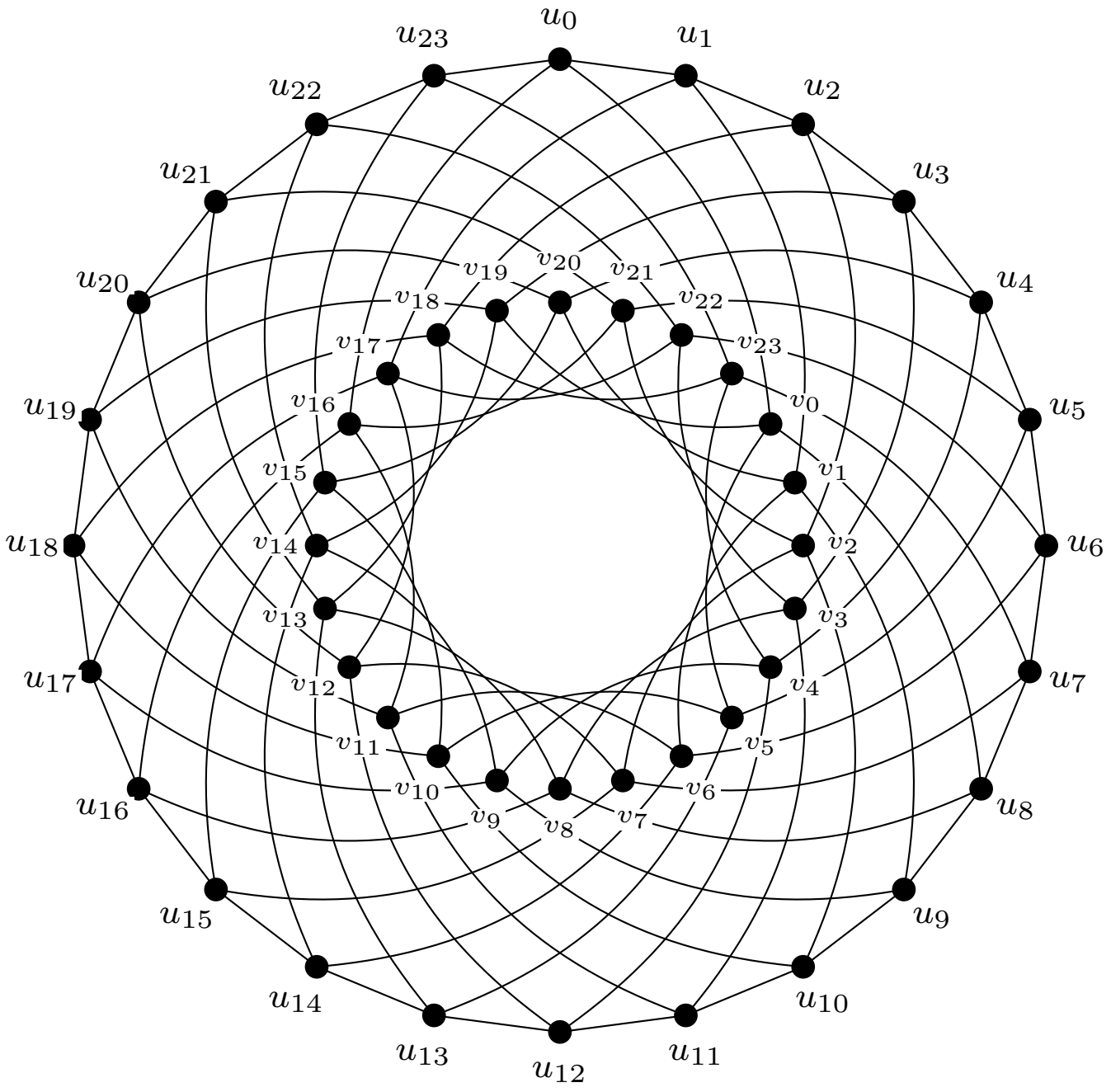
\begin{figure}[h]
\centering
\begin{tikzpicture}[scale=1.3, rotate=90]

\def\rin{1.5cm}
\def\rout{3cm}
\def\rinlabels{1.75cm}
\def\routlabels{3.25cm}

\def\n{24}
\def\a{8}
\def\r{5}

\def\colorA{black}
\def\colorB{black}

\foreach \i in {0,...,\numexpr\n-1} {
    \pgfmathsetmacro{\angle}{360/\n * \i}
    \coordinate (A\i) at ({-\angle}:\rout);
    \coordinate (B\i) at ({-\angle-60}:\rin);
}

\foreach \i in {0,...,\numexpr\n-1} {
    \pgfmathtruncatemacro{\ipone}{mod(\i+1,\n)}
    \pgfmathtruncatemacro{\ipr}{mod(\i+\r,\n)}
    \pgfmathtruncatemacro{\ipa}{mod(\i+\a,\n)}
    \draw (A\i) -- (A\ipone);
    \draw[bend right=30] (B\i) to (B\ipr);
    \draw[bend left=25] (A\i) to (B\i);
    \draw[bend left=25] (B\i) to (A\ipa);
}

\foreach \i in {0,...,\numexpr\n-1} {
    \pgfmathsetmacro{\angle}{360/\n * \i}

    \node[
        draw, circle, fill=\colorB,
        minimum size=5pt, inner sep=0pt
    ] at (A\i) {};

    \node[
        draw, circle, fill=\colorA,
        minimum size=5pt, inner sep=0pt
    ] at (B\i) {};

    \node[
        font=\scriptsize,
        fill=white, inner sep=0.5pt
    ] at ({-\angle}:\routlabels) {\(u_{\i}\)};

    \node[
        font=\tiny,
        fill=white, inner sep=0.5pt
    ] at ({-\angle-60}:\rinlabels) {\(v_{\i}\)};
}

\end{tikzpicture}
\caption{The Rose window graph \(R_{24}(8,5)\).}
\label{fig:RW_24(8,5)}
\end{figure}

The classification of edge-transitive Rose window graphs was conjectured in~\cite{Wilson08} and later confirmed in~\cite{KKM10}. Using \(R_n(a,r)\cong R_n(-a,r)\) and \(R_n(a,r)=R_n(a,-r)\), all edge-transitive Rose window graphs fall into the following four families~\cite{KKM10}:

\begin{enumerate}
\item[\textup{(i)}] \(R_n(2,1)\), where \(n\ge3\);
\item[\textup{(ii)}] \(R_{2m}(m-2,m-1)\), where \(m\ge3\);
\item[\textup{(iii)}] \(R_{12m}(3m+2\varepsilon,3m-\varepsilon)\), where \(m\ge1\) and \(\varepsilon\in\{1,-1\}\);
\item[\textup{(iv)}] \(R_{2m}(2b,r)\), where \(m\ge2\), \(2\le2b\le m\), \(\modulo{b^2}{\pm1}{m}\), and \(r\in\{1,m-1\}\) is odd.
\end{enumerate}

Note that all edge-transitive Rose window graphs are also vertex-transitive. In this section, we investigate distance magic labelings and self-reverse distance magic labelings within each of these families and establish the following theorem.

\begin{theorem}\label{theorem:RWfamilies}
Let \(n,m,b \) and \(r\) be positive integers. The following statements hold.
\begin{enumerate}
\item[\textup{(i)}] The graph \(R_n(2,1)\) is distance magic for all \(n\ge3\).
\item[\textup{(ii)}] The graph \(R_{2m}(m-2,m-1)\) is not distance magic for any \(m \ge 3\).
\item[\textup{(iii)}] Let \(\varepsilon\in\{1,-1\}\). If \(R_{12m}(3m+2\varepsilon,3m-\varepsilon)\) is distance magic, then \(\gcd(12m,3m+2\varepsilon)=8\) or equivalently, \(\modulo{m}{2\varepsilon}{8}\).
\item[\textup{(iv)}] Let \(m\ge2\) and \(2\le2b\le m\) e such that \(\modulo{b^2}{\pm1}{m}\), and let \(r\in\{1,m-1\}\) be odd. Set \(d_1=\gcd(m,b+1)\) and \(d_2=\gcd(m,b-1)\). The graph \(R_{2m}(2b,r)\) is distance magic if and only if
\begin{enumerate}
\item[(a)] \(r=1\), \(\modulo{b^2}{1}{m}\) and \(\lcm(d_1,d_2)=m\), or
\item[(b)] \(r=m-1\), \(\modulo{b^2}{1}{m}\) and \(\modulo{m}{2}{4}\).
\end{enumerate}
\end{enumerate}
Moreover, every distance magic graph in families~\textup{(i)} and~\textup{(iv)} admits a self-reverse distance magic labeling.
\end{theorem}

Our approach is as follows. Using the theory of group characters we obtain the necessary conditions for edge-transitive Rose window graphs to be distance magic. To prove the sufficiency claims in Theorem~\ref{theorem:RWfamilies}, we provide explicit self-reverse distance magic labelings of these graphs. More precisely, we first recall the relevant results from~\cite{KMMM15} and apply them to the natural action of the corresponding cyclic group on a Rose window graph. For \(R_n(a,r)\), this action has the two vertex orbits, \(\{u_i:i\in\ZZ_n\}\) and \(\{v_i:i\in\ZZ_n\}\). The resulting character description of the eigenspace corresponding to the eigenvalue~\(0\), together with the necessary condition from Lemma~\ref{lemma:zero}, provides the main tool for proving nonexistence of distance magic labelings. We apply the obtained tools to the four families separately. Note that the family~\textup{(i)} consists of wreath graphs so part~\textup{(i)} and the corresponding assertion about self-reverse labelings follow from the results in Subsection~\ref{subsec:wr}. We show that family~\textup{(ii)} contains no distance magic graphs. In family \textup{(iv)}, we provide necessary conditions, and show that they are sufficient by constructing explicit self-reverse distance magic labelings in both cases \(r=1\) and \(r=m-1\). For family~\textup{(iii)}, we obtain a necessary condition for the graph to be distance magic. However, this condition is not sufficient, as a computational search excludes \(R_{24}(8,5)\). The existence problem remains open for the other graphs in this family satisfying the condition.

\subsection{Characters and necessary conditions}
\label{subsec:RW-characters}

To determine which Rose window graphs are not distance magic, we want to use Lemma~\ref{lemma:zero}. In order to do so, we first have to see when a Rose window graph is singular and how to describe its \(0\)-eigenspace. We will establish these spectral properties using the theory of group characters, adopting the character description of eigenspaces developed in~\cite[Section~3]{KMMM15}. The authors in~\cite{KMMM15} considered a general situation where a transitive permutation group has a semiregular abelian subgroup. Since in our case, the automorphism group of an edge-transitive Rose window graph \(R_n(a,r)\) has a cyclic semiregular subgroup~\(\langle\rho\rangle\), where \( u_i^\rho=u_{i+1}\) and \(v_i^\rho=v_{i+1}\) for all \(i \in \ZZ_n\), which has precisely two orbits (namely \(\{u_i:i\in\ZZ_n\}\) and \(\{v_i:i\in\ZZ_n\}\)), we will state only those results from~\cite{KMMM15} that are relevant for our situation. Throughout, vectors are row vectors and eigenspaces are taken over~\(\CC\).

Let \(G\) be a transitive permutation group on a finite set~\(X\) of size~\(2n\) and let \(H\le G\) be a cyclic semiregular subgroup of order~\(n\) with two orbits \(X_1\) and \(X_2\). Thus, no nonidentity element of~\(H\) fixes a point of \(X\). Identify the elements of~\(H\) with the elements of~\(\ZZ_n\) and choose representatives \(b_1\in X_1\) and \(b_2\in X_2\). Then each point of~\(X_i\) has a unique expression~\(b_i^h\), where \(h\in\ZZ_n\). We order~\(X\) as
\[b_1^0,b_1^1,\ldots,b_1^{n-1}, b_2^0,b_2^1,\ldots,b_2^{n-1}.\]
Let \(\Gamma\) be a graph on~\(X\) such that \(G\le\Aut(\Gamma)\). For \(i,j\in\{1,2\}\), define \(S_{ij}=\{h\in\ZZ_n:b_i\sim b_j^h\}.\) The array \(S=(S_{ij})_{1\le i,j\le2}\) is called the \emph{symbol} of~\(\Gamma\) relative to~\(H\), the ordering of~\(X\) and the chosen representatives. Observe that since \(\Gamma\) is undirected, \(S_{ji}=-S_{ij}\).

Denote by \(H^*\) the group of irreducible characters of~\(H\). Its elements are~\(\chi_k\), \(k \in \ZZ_n\), where \(\chi_k(h)=e^{2\pi\mathrm{i}kh/n}\) for each \(h\in\ZZ_n\). For \(\chi\in H^*\) and \(T\subseteq H\), set
\[ \mathbf v_\chi=(\chi(0),\chi(1),\ldots,\chi(n-1)) \quad \textrm{and} \quad \chi(T)=\sum_{h\in T}\chi(-h),\] 
where \(\chi(\varnothing)=0\), and define \(\chi(S)= (\chi(S_{ij}))_{1\le i,j\le2}.\) The minus sign in the character sum follows the convention in~\cite{KMMM15}, where matrices act on row vectors (on the right). For \(\lambda\in\mathbb C\), let \( K_{S,\lambda} =\{\chi\in H^*:\det(\chi(S)-\lambda I_2)=0\}\). For each \(\chi\in K_{S,\lambda}\), denote by~\(V_{\lambda,\chi}\) the (left) \(\lambda\)-eigenspace of~\(\chi(S)\). Our analysis will be based on the following result, which can be extracted from~\cite[Propositions~3.1 and~3.2]{KMMM15}. 

\begin{proposition}\label{prop:character-decomposition}
With the notation above, the spectrum of \(\Gamma\) is the union (counting multiplicities) of the spectra of the matrices \(\chi(S)\), where \(\chi\in H^*\). Moreover, if~\(\lambda\) is an eigenvalue of~\(\Gamma\), then its eigenspace \(W_\lambda\) satisfies
\[ W_\lambda =\bigoplus_{\chi\in K_{S,\lambda}} V_{\lambda,\chi} \otimes\langle\mathbf v_\chi\rangle. \]
\end{proposition}
Here, for \((\alpha,\beta)\in V_{\lambda,\chi}\) the tensor product appearing in the decomposition is
\[ (\alpha,\beta)\otimes\mathbf v_\chi =
(\alpha\chi(0),\ldots,\alpha\chi(n-1), \beta\chi(0),\ldots,\beta\chi(n-1)).\]
Consequently, each \(\mathbf w\in W_\lambda\) can be written as a sum of such vectors and its coordinates satisfy
\[ \mathbf w_{b_1^h} =\sum_{\chi\in K_{S,\lambda}}\alpha_\chi\chi(h) \quad \textrm{and} \quad \mathbf w_{b_2^h} =\sum_{\chi\in K_{S,\lambda}}\beta_\chi\chi(h),\]
where \((\alpha_\chi,\beta_\chi)\in V_{\lambda,\chi}\). \\

We now focus on this description for edge-transitive Rose window graphs~\(\Gamma=R_n(a,r)\). In fact, our first two results (Lemma~\ref{lemma:RW-admissible} and Lemma~\ref{lemma:RWzero}) are more general, giving this description for all vertex-transitive Rose window graphs. In this case, we can therefore take \(G=\Aut(\Gamma)\). Denote the cyclic semiregular subgroup \(\langle\rho\rangle\) by~\(H\). Identifying~\(\rho^h\) with \(h\in\ZZ_n\) and choosing representatives \(b_1=u_0, b_2=v_0\) we obtain the symbol
\[ S= 
\begin{pmatrix}
S_{1,1}&S_{1,2}\\
S_{2,1}&S_{2,2}
\end{pmatrix} =
\begin{pmatrix}
\{1,-1\}&\{0,-a\}\\
\{0,a\}&\{r,-r\}
\end{pmatrix}.
\]
Consequently,
\[ \chi_k(S)=
\begin{pmatrix}
2\cos(2\pi k/n)&1+e^{2\pi\mathrm{i}ka/n}\\
1+e^{-2\pi\mathrm{i}ka/n}&2\cos(2\pi kr/n)
\end{pmatrix}.
\]
Notice that the character \(\chi_0\) gives the all-\(2\) matrix, so~\(0\) is an eigenvalue of~\(\Gamma\). For~\(\Gamma\) to be distance magic, however, Lemma~\ref{lemma:zero} requires a corresponding eigenvector whose entries are the distinct elements of~\(\mathcal I_{2n}\).

For \(R_n(a,r)\), we call a character \(\chi_k\) of~\(\ZZ_n\) \emph{admissible} if \(\chi_k\in K_{S,0}\) and we call~\(k\) an \emph{admissible index}. The set of admissible indices is denoted by \(\mathcal K_{n,a,r}\). Thus, \(\mathcal K_{n,a,r} = \{k\in\ZZ_n:\det\chi_k(S)=0\}.\)

\begin{lemma}\label{lemma:RW-admissible}
Let \(R_n(a,r)\) be a vertex-transitive Rose window graph. An index \(k\in\ZZ_n\) is admissible for \(R_n(a,r)\) if and only if
\begin{equation}\label{eq:RW-admissible}
\cos^2\left(\frac{\pi ka}{n}\right)=\cos\left(\frac{2\pi k}{n}\right)\cos\left(\frac{2\pi kr}{n}\right).
\end{equation}
\end{lemma}

\begin{proof}
Expanding the determinant gives
\[
\begin{aligned}
\det\chi_k(S)=0
&\iff
4\cos\left(\frac{2\pi k}{n}\right) \cos\left(\frac{2\pi kr}{n}\right) =
(1+e^{2\pi\mathrm{i}ka/n}) (1+e^{-2\pi\mathrm{i}ka/n})\\
&\iff
4\cos\left(\frac{2\pi k}{n}\right) \cos\left(\frac{2\pi kr}{n}\right) =
2+2\cos\left(\frac{2\pi ka}{n}\right)\\
&\iff
\cos\left(\frac{2\pi k}{n}\right) \cos\left(\frac{2\pi kr}{n}\right) =
\cos^2\left(\frac{\pi ka}{n}\right).
\end{aligned} 
\]
\end{proof}

\noindent By Proposition~\ref{prop:character-decomposition}, every
\(\mathbf w\in W_0\) has coordinates
\[ \mathbf w_{u_i} =\sum_{k\in\mathcal K_{n,a,r}}\alpha_k\chi_k(i) \quad \textrm{and} \quad \mathbf w_{v_i} =\sum_{k\in\mathcal K_{n,a,r}}\beta_k\chi_k(i), \]
where \((\alpha_k,\beta_k)\in V_{0,\chi_k}\). This yields the following necessary condition which will be used in the subsequent subsections. The proof is a straightforward consequence of Lemma~\ref{lemma:zero} as we can take into account only the first \(n\) entries of \(0\)-eigenvectors (which are of length \(2n\)). These correspond to the vertices~\(u_i\), \(i \in \ZZ_n\), so it suffices to find two entries corresponding to \(u_i, u_j\), \(i \ne j\) that agree in every \(0\)-eigenvector. 

\begin{lemma}\label{lemma:RWzero}
Let \(\Gamma=R_n(a,r)\) be a vertex-transitive Rose window graph. If there exist distinct \(i,j\in\ZZ_n\) such that \(\chi_k(i)=\chi_k(j)\) for all \(k\in\mathcal K_{n,a,r}\), then \(\Gamma\) is not distance magic.
\end{lemma}

\subsection{Family (\textup{ii})} \label{subsec:F(ii)}
\begin{proposition}
Let \(m \ge 3\) be an integer and let \(\Gamma=R_{2m}(m-2,m-1)\). Then \(\Gamma\) is not distance magic. 
\end{proposition}

\begin{proof}
By Lemma~\ref{lemma:RW-admissible}, \(k\in\ZZ_{2m}\) is admissible for \(\Gamma\) if and only if
\begin{equation}\label{eq:II}
\cos^2\left(\frac{\pi k}{2}-\frac{\pi k}{m}\right)
=\cos\left(\frac{\pi k}{m}\right)
 \cos\left(\pi k-\frac{\pi k}{m}\right).
\end{equation}
Depending on whether \(k\) is odd or even,~\eqref{eq:II} becomes
\[ \sin^2\left(\frac{\pi k}{m}\right) =-\cos^2\left(\frac{\pi k}{m}\right)
\quad \textrm{or} \quad  
\cos^2\left(\frac{\pi k}{m}\right) =\cos^2\left(\frac{\pi k}{m}\right), \]
respectively. The former equality never holds, while the latter always does. Thus, the admissible indices are precisely the even indices, that is,
\( \mathcal K_{2m,m-2,m-1} =\{k\in\ZZ_{2m}:2\mid k\}.\) For each \(k \in \mathcal K_{2m,m-2,m-1}\) we have
\[ \chi_k(m) =e^{2\pi\mathrm{i}km/(2m)} =e^{\pi\mathrm{i}k} =1 =\chi_k(0). \]
Since \(0\ne m\) in \(\ZZ_{2m}\), Lemma~\ref{lemma:RWzero} implies that \(\Gamma\) is not distance magic.
\end{proof}

\subsection{Family (\textup{iii})} \label{subsec:F(iii)}

\begin{proposition} \label{prop:RW3}
Let \(m \ge 1\) be an integer, \(\varepsilon \in \{1,-1\}\) and let \(\Gamma=R_{12m}(3m+2\varepsilon,3m-\varepsilon)\). If~\(\Gamma\) is distance magic, then \(\gcd(12m,3m+2\varepsilon)= 8\).
\end{proposition}

\begin{proof}
By Lemma~\ref{lemma:RW-admissible}, \(k\in\ZZ_{12m}\) is admissible for \(\Gamma\) if and only if
\begin{equation}\label{eq:III}
\cos^2\left(\frac{\pi k}{4}+\frac{\varepsilon\pi k}{6m}\right) =\cos\left(\frac{\pi k}{6m}\right) \cos\left(\frac{\pi k}{2}-\frac{\varepsilon\pi k}{6m}\right).
\end{equation}
Suppose first that~\(k\) is even and let \(k=2k'\). Equation~\eqref{eq:III} becomes
\[\cos^2\left(\frac{\pi k'}2+\frac{\varepsilon\pi k'}{3m}\right)
=\cos\left(\frac{\pi k'}{3m}\right)\cos\left(\pi k'-\frac{\varepsilon\pi k'}{3m}\right).\]
This is further equivalent to
\[\cos^2\left(\frac{\pi k'}{3m}\right) =\cos^2\left(\frac{\pi k'}{3m}\right) \quad \textrm{ or } \quad
\sin^2\left(\frac{\pi k'}{3m}\right) =-\cos^2\left(\frac{\pi k'}{3m}\right),\]
depending on whether \(k'\) is even or \(k'\) is odd, respectively.
The latter case is impossible. Thus, even admissible indices are exactly those divisible by~\(4\).

Now assume that~\(\Gamma\) is distance magic. If there are no odd admissible indices, then each \(k\in\mathcal K_{12m,3m+2\varepsilon,3m-\varepsilon}\) is divisible by~\(4\) and hence
\[ \chi_k(3m) =e^{2\pi\mathrm{i}k(3m)/(12m)} =e^{\pi\mathrm{i}k/2} =1=\chi_k(0).\]
Since \(0\) and \(3m\) are distinct elements of \(\ZZ_{12m}\), Lemma~\ref{lemma:RWzero} implies that~\(\Gamma\) is not distance magic, a contradiction. Therefore, there exists an odd admissible index. Let \(k\in\mathcal K_{12m,3m+2\varepsilon,3m-\varepsilon}\) be odd. We show that this implies \(\gcd(12m,3m+2\varepsilon)= 8\). To see this, set \(z=\pi k/(6m)\). Since 
\( \cos\left(\pi k/2-\varepsilon z\right) =\varepsilon(-1)^{(k-1)/2}\sin z,\) equation~\eqref{eq:III} gives
\begin{align*}
\left(\cos\frac{\pi k}{4}\cos z-\varepsilon\sin\frac{\pi k}{4}\sin z\right)^2
 &=\varepsilon(-1)^{(k-1)/2}\cos z\sin z,\\
 \frac12\cos^2z+\frac12\sin^2z-\varepsilon(-1)^{(k-1)/2}\cos z\sin z
 &=\varepsilon(-1)^{(k-1)/2}\cos z\sin z,\\
 \frac12\left(1-\varepsilon(-1)^{(k-1)/2}\sin(2z)\right)
 &=\frac\varepsilon2(-1)^{(k-1)/2}\sin(2z).
\end{align*}
Therefore,
\begin{equation}\label{eq:oddIII}
\sin\left(\frac{\pi k}{3m}\right)=\frac\varepsilon 2(-1)^{(k-1)/2} =
\begin{cases}
\frac\varepsilon2,&\modulo{k}{1}{4} \\
-\frac\varepsilon2,&\modulo{k}{3}{4}.
\end{cases}
\end{equation}
Suppose that \(\modulo{k}{1}{4}\). Then
\begin{equation}\label{eq:oddIIIa}
  \frac{\pi k}{3m} =\frac{\varepsilon\alpha\pi}{6}+2t\pi,
\end{equation}
for some \(\alpha\in\{1,5\}\) and \(t\in\ZZ\), and hence \(m=2k/(\varepsilon\alpha+12t).\) Since \(\varepsilon\alpha+12t\) is odd and divides \(2k\), it divides~\(k\). Thus, \(k=(\varepsilon\alpha+12t)k_0\) and \(m=2k_0\) for some \(k_0\in\ZZ\). As \(\modulo{\alpha}{1}{4}\) and \(\modulo{k}{1}{4}\), we obtain \(\modulo{k_0}{\varepsilon}{4}\) and therefore \(\modulo{m}{2\varepsilon}{8}\).
Similarly, if \(\modulo{k}{3}{4}\), then we get~\eqref{eq:oddIIIa} for some \(\alpha\in\{-1,-5\}\) and \(t\in\ZZ.\) Thus, \(k=(\varepsilon\alpha+12t)k_0\) and \( m=2k_0\) for some \(k_0\in\ZZ\). Then \(\modulo{3}{-\varepsilon k_0}{4}\), so again \(\modulo{k_0}{\varepsilon}{4}\) and \(\modulo{m}{2\varepsilon}{8}\). 
Consequently, in both cases we get \(\modulo{m}{2\varepsilon}{8}\). This is equivalent to \(\gcd(12m,3m+2\varepsilon)=8\).  Indeed, every common divisor of \(12m\) and \(3m+2\varepsilon\) divides \(4(3m+2\varepsilon)-12m=8\varepsilon\), and both \(12m\) and \(3m+2\varepsilon\) are divisible by~\(8\) precisely when \(\modulo{m}{2\varepsilon}{8}\). 
\end{proof}

The condition obtained for family~\textup{(iii)} is necessary but not sufficient. Indeed, the smallest graph satisfying it is \(R_{24}(8,5)\), shown in Figure~\ref{fig:RW_24(8,5)}, and it is not distance magic. This was verified by a brute-force computational search. It remains open which of the other graphs satisfying the condition admit a (self-reverse) distance magic labeling.

We mention that \(R_{24}(8,5)\), which has order~\(48\), is the first graph of even order encountered in our investigation that is not excluded by Corollary~\ref{cor:kernel-collision}, but nevertheless admits no distance magic labeling. Thus, although this criterion has been surprisingly effective for the graphs of even order considered so far, satisfying its necessary condition does not guarantee the existence of a distance magic labeling.


\subsection{Family (\textup{iv})} \label{subsec:F(iv)}

The cases with \(r=1\) and \(b=1\) are wreath graphs and have already been treated in Subsection~\ref{subsec:wr}. Throughout this subsection we therefore assume that~\(m>2\).

\begin{proposition}\label{prop:RW4-necessary}
Let \(m>2\) and \(b\) be integers such that \(2\le2b\le m\) and \(\modulo{b^2}{\pm1}{m}\), and let \(r\in\{1,m-1\}\) be odd. Let \(\Gamma=R_{2m}(2b,r)\) and set \(d_1=\gcd(m,b+1)\) and \(d_2=\gcd(m,b-1)\). If \(\Gamma\) is distance magic, then the following hold:
\begin{enumerate}
\item[{(a)}] If \(r=1\), then \(\lcm(d_1,d_2)=m\) and \(\modulo{b^2}{1}{m}\).
\item[\textup{(b)}] If \(r=m-1\), then \(\modulo{m}{2}{4}\) and \(\modulo{b^2}{1}{m}\).
\end{enumerate}
\end{proposition}

\begin{proof}
By Lemma~\ref{lemma:RW-admissible}, an index \(k\in\ZZ_{2m}\) is admissible for \(\Gamma\) if and only if
\begin{equation}\label{eq:RW4-admissible}
\cos^2\left(\frac{\pi kb}{m}\right) = \cos\left(\frac{\pi k}{m}\right) \cos\left(\frac{\pi kr}{m}\right).
\end{equation}
Assume that \(\Gamma\) is distance magic. We distinguish two cases depending on whether \(r=1\) or \(r=m-1\).

\noindent
\emph{Case} \(r=1\): In this case, \(\Gamma=R_{2m}(2b,1)\). Equation~\eqref{eq:RW4-admissible} is then equivalent to \(\pi kb/m =\pm \pi k/m+t\pi\) for some \(t\in\ZZ\). Thus, \(k\) is admissible if and only if \(m\mid k(b+1)\) or \(m\mid k(b-1),\) or equivalently,
\begin{equation}\label{eq:RW4-r1-indices}
\frac{m}{d_1}\mid k \qquad\text{or}\qquad \frac{m}{d_2}\mid k.
\end{equation}
Set \(d=\lcm(d_1,d_2)\) and note that by definition of \(d_1\) and \(d_2\), we have \(d \le m\). We claim that \(d=m\). Suppose that \(d<m\). By~\eqref{eq:RW4-r1-indices}, every admissible index has the form \(k=(m/d_j)t\), where \(j\in\{1,2\}\) and \(t\in\ZZ\). Therefore, for each \(k\in\mathcal K_{2m,2b,1}\),
\[ \chi_k(2d) =e^{2\pi\mathrm{i}k(2d)/(2m)} =e^{2\pi\mathrm{i}td/d_j} =1=\chi_k(0). \]
Since \(2d<2m\), Lemma~\ref{lemma:RWzero} contradicts the assumption that \(\Gamma\) is distance magic. Hence \(d=m\). It remains to show that \(\modulo{b^2}{1}{m}\). Suppose that \(\modulo{b^2}{-1}{m}\). Since each of \(d_1,d_2\) divides~\(m\), they both divide \(b^2+1\), while by definition both of them also divide \(b^2-1\). Hence \(d_1\) and \(d_2\) divide~\(2\). Thus \(m=d\le2\), a contradiction. Hence \(\modulo{b^2}{1}{m}\), as claimed. \\

\noindent
\emph{Case} \(r=m-1\). In this case, \(\Gamma=R_{2m}(2b,m-1)\). Since \(r\) is odd, \(m\) is even, and \(\modulo{b^2}{\pm1}{m}\) implies that~\(b\) is odd. Using
\[ \cos\left(\frac{\pi k(m-1)}m\right) =(-1)^k\cos\left(\frac{\pi k}m\right),\]
we may rewrite~\eqref{eq:RW4-admissible} as
\begin{equation}\label{eq:RW4-rm1}
\cos^2\left(\frac{\pi kb}{m}\right)=(-1)^k\cos^2\left(\frac{\pi k}{m}\right).
\end{equation}
We first show that \(\modulo{m}{2}{4}\). Suppose to the contrary, that \(\modulo{m}{0}{4}\). If~\(k\) is an odd admissible index, equation~\eqref{eq:RW4-rm1} forces both sides to be zero. In particular, \(\cos(\pi k / m) = 0\), so \(k=m(2t+1)/2\) for some~\(t \in \ZZ\). Since \(m/2\) is even, this contradicts the assumption that~\(k\) is odd. Hence each admissible index is even and for all \(k\in\mathcal K_{2m,2b,m-1}\),
\[ \chi_k(m)=e^{\pi\mathrm{i}k}=1=\chi_k(0). \]
Since \(0\) and \(m\) are distinct elements of \(\ZZ_{2m}\), Lemma~\ref{lemma:RWzero} again gives a contradiction. Consequently, \(\modulo{m}{2}{4}\).

It remains to show that \(\modulo{b^2}{1}{m}\). Suppose that \(\modulo{b^2}{-1}{m}\). As in the previous case, this implies that both \(d_1,d_2\) divide~\(2\). Since~\(m\) is even and~\(b\) is odd, we have \(d_1=d_2=2\). If~\(k\) is odd and admissible, the same argument as above shows that \(k=m(2t+1)/2\) for some~\(t \in \ZZ\). In~\(\ZZ_{2m}\), we get \(k \in \{m/2,3m/2\}\). If~\(k\) is even, \eqref{eq:RW4-rm1} becomes the same as~\eqref{eq:RW4-admissible} with \(r=1\), so the argument from Case~\(r=1\) shows that such a~\(k\) is admissible if and only if~\eqref{eq:RW4-r1-indices} holds. Therefore, in \(\ZZ_{2m}\)  \(k \in \{0,m\}\). Since each \(k \in \{0, m/2, m, 3m/2\}\) indeed satisfies~\eqref{eq:RW4-rm1}, \(\mathcal K_{2m,2b,m-1}=\{tm/2 \colon t \in \{0,1,2,3\}\}.\) For each such index \(k=tm/2\), we obtain
\[ \chi_k(4) =e^{2\pi\mathrm{i}(tm/2)\cdot4/(2m)} =e^{2\pi\mathrm{i}t} =1=\chi_k(0). \]
Since \(m>2\), the elements \(0\) and \(4\) are distinct in \(\ZZ_{2m}\), which again contradicts Lemma~\ref{lemma:RWzero}. Therefore, \(\modulo{b^2}{1}{m}\), as claimed.
\end{proof}

The preceding proposition gives necessary conditions for a graph in family~\textup{(iv)} to be distance magic. We now show that these conditions are also sufficient. We consider the cases \(r=1\) and \(r=m-1\) separately
and construct a self-reverse distance magic labeling for each case.

\begin{notation}\label{not:RW4-r1}
Let \(m>2\) and \(b\) be integers such that \(2<2b\le m\) and \(\modulo{b^2}{1}{m}\), and set \(d_1=\gcd(m,b+1)\), \(d_2=\gcd(m,b-1)\) and \(e=\gcd(m,2)\). Suppose that \(\lcm(d_1,d_2)=m\). If~\(m\) is odd, take \(\varepsilon=1\), while if~\(m\) is even, take \(\varepsilon\in\{1,-1\}\) such that \(\modulo{b+\varepsilon}{2}{4}\).
Set \( \delta_1=\gcd(m,b+\varepsilon),\) \(\delta_2=\gcd(m,b-\varepsilon),\) \(\mu=2\delta_1/e\) and \(\lambda=2\delta_2.\)
\end{notation}

Note that \(\{\delta_1,\delta_2\}=\{d_1, d_2\}\), and so \(\gcd(\delta_1,\delta_2)=e\) and \(\delta_1\delta_2=em\).  Moreover, when \(m\) is even, the choice of \(\varepsilon\) ensures that \(\delta_1/e\) is odd. Consequently, \(\gcd(\delta_1/e,\delta_2)=1\), \(\mu\lambda=4m\) and \(\gcd(\mu,\lambda)=2\). Each even element of~\(\ZZ_{2m}\) can thus be uniquely written as \(i\mu+j\lambda\), where \(0\le i<\delta_2\) and \(0\le j<\delta_1/e\). Consequently, each element~\(x\) of~\(\ZZ_{2m}\) has a unique expression \(x=i\mu+j\lambda+\nu\), where additionally \(\nu\in\{0,1\}\). In this case, we will say that the parameters \(i,j,\nu\) correspond to~\(x\).

\begin{lemma}\label{lemma:RW4-r1-b}
With reference to Notation~\ref{not:RW4-r1}, there exists a unique \(b'\in\{b,b+m\}\) such that \(\modulo{b'}{\varepsilon}{\lambda}\). Moreover, \(\modulo{b'}{-\varepsilon}{\mu}\).
\end{lemma}

\begin{proof}
Since \(\modulo{b}{\varepsilon}{\delta_2}\) and \(\lambda=2\delta_2\), we have \(\modulo{b}{\varepsilon}{\lambda}\) or \(\modulo{b}{\varepsilon+\delta_2}{\lambda}\). As \(m/\delta_2=\delta_1/e\) is odd, \(\modulo{m}{\delta_2}{\lambda}\), so exactly one of \(b\) and \(b+m\) is congruent to \(\varepsilon\) modulo~\(\lambda\). Denote this one by \(b'\). If \(m\) is even, then \(\mu=\delta_1\) and \(\delta_1\) divides both \(b+\varepsilon\) and \(m\), so \(\mu\) divides \(b'+\varepsilon\). If \(m\) is odd, then \(\delta_1\) is odd and divides \(b'+\varepsilon\), while \(\modulo{b'}{\varepsilon}{\lambda}\) implies that \(b'+\varepsilon\) is even. Hence \(2\delta_1\) divides \(b'+\varepsilon\). Therefore, in both cases \(\modulo{b'}{-\varepsilon}{\mu}\).
\end{proof}

\begin{proposition}\label{prop:RW4-r1}
With reference to Notation~\ref{not:RW4-r1}, let \(\Gamma=R_{2m}(2b,1)\). For each \(x \in \ZZ_{2m}\), let \(i,j,\nu\) be the parameters corresponding to~\(x\) and define \(\ell(u_x) =2(i\mu+2j+\nu)-4m+1\). Additionally, choose \(b' \in \{b,b+m\}\) such that \(\modulo{b'}{\varepsilon}{\lambda}\) and then for each \(x \in \ZZ_{2m}\) let \(\ell(v_x)=-\ell(u_{x+b'})\). Then \(\ell\) is a self-reverse distance magic labeling of~\(\Gamma\).
\end{proposition}

\begin{proof}
Note that by Lemma~\ref{lemma:RW4-r1-b}, the integer \(b'\) exists and is unique. Define \(\tau\colon V(\Gamma)\to V(\Gamma)\) by \(\tau(u_x)=v_{x-b'}\) and \(\tau(v_x)=u_{x+b'}\). Clearly, \(\tau\) is an involution and hence a bijection. Since \(\modulo{2b'}{2b}{2m}\), it interchanges rim edges with hub edges and in-spokes with out-spokes, and hence \(\tau\in\Aut(\Gamma)\). Moreover, \(\ell(\tau(v))=-\ell(v)\) for all \(v\in V(\Gamma)\). By Lemma~\ref{lemma:opposite-weights} it thus suffices to show that~\(\ell\) is a bijection from~\(V(\Gamma)\) to~\(\mathcal{I}_{4m}\) and that~\(\ell\) satisfies the local condition at the vertices \(u_x\) with \(x \in \ZZ_{2m}\).

Observe that for each \(x\in\ZZ_{2m}\),
\[-4m+1\le\ell(u_x)\le 2\left((\delta_2-1)\mu+2\left(\delta_1/e-1\right)+1\right)-4m+1=-1. \]
Thus, for each \(x \in \ZZ_{2m}\) we have that \(\ell(u_x) \in \mathcal I_{4m}\) and \(\ell(u_x) < 0\), and since \(\ell(\tau(v))=-\ell(v)\) for all \(v\in V(\Gamma)\) we also have that \(\ell(v_x) \in \mathcal I_{4m}\) and \(\ell(v_x) > 0\) for all \(x \in \ZZ_{2m}\). To prove that \(\ell\) is a bijection, it suffices to show that \(\ell(u_x) \ne \ell(u_{x'})\) for each pair of distinct \(x, x' \in \ZZ_{2m}\). Suppose that \(\ell(u_x)=\ell(u_{x'})\) for some \(x, x' \in \ZZ_{2m}\) and let \(i,j,\nu\) and \(i',j',\nu'\) be the parameters corresponding to \(x\) and \(x'\), respectively. Then \(i\mu+2j+\nu=i'\mu+2j'+\nu'\). Since \(\mu\) is even, \(\nu=\nu'\) and hence \( (i-i')\mu/2=j'-j\). As \(\mu/2=\delta_1/e\) and \(0\le j,j'<\delta_1/e\), it follows that \(j=j'\) and consequently \(i=i'\). Thus, \(x=x'\) and so \(\ell\) is a bijection.

We now verify the local condition at the vertices \(u_x\) with \(x \in \ZZ_{2m}\). By definition of~\(\ell(v_x)\) and since \(\modulo{2b'}{2b}{2m}\),
\begin{equation}\label{eq:RW4-r1-local-condition}
\sum_{v\in\Gamma(u_x)}\ell(v) =\ell(u_{x-1})+\ell(u_{x+1}) -\ell(u_{x+b'})-\ell(u_{x-b'}).
\end{equation}
For each \(x\in\ZZ_{2m}\), let \(i,j,\nu\) be the parameters corresponding to~\(x\) and set \(\ell_1(x)=2i\mu-4m+1\) and \(\ell_2(x)=4j+2\nu\), so that \(\ell(u_x)=\ell_1(x)+\ell_2(x)\). We show that the right-hand side of~\eqref{eq:RW4-r1-local-condition} equals~\(0\) by proving that for ech \(x \in \ZZ_{2m}\)
\begin{equation} \label{eq:RW4-r1-local-condition2}
\ell_1(x\pm b')=\ell_1(x\pm\varepsilon)\quad \textrm{and} \quad \ell_2(x\pm b')=\ell_2(x\mp\varepsilon).
\end{equation}
Let \(x,x'\in\ZZ_{2m}\), and let \(i,j,\nu\) and \(i',j',\nu'\) be the parameters corresponding to \(x\) and \(x'\), respectively. Suppose that \(\modulo{x'}{x}{\lambda}\). Since \(\lambda\) is even, \(x\) and \(x'\) have the same parity and so \(\nu=\nu'\). Consequently, \(\modulo{(i'-i)\mu}{0}{\lambda}\). Since \(\gcd(\mu,\lambda)=2\), we obtain \(\modulo{i'}{i}{\lambda/2}\). As \(\lambda/2=\delta_2\) and \(0\le i,i'<\delta_2\), it follows that \(i=i'\) and hence \(\ell_1(x')=\ell_1(x)\). Similarly, if \(\modulo{x'}{x}{\mu}\), then \(\nu=\nu'\) and \(\modulo{(j'-j)\lambda}{0}{\mu}\). Since \(\mu/2=\delta_1/e\) and \(0\le j,j'<\delta_1/e\), we obtain \(j=j'\) and hence \(\ell_2(x')=\ell_2(x)\). 

By assumption, \(\modulo{b'}{\varepsilon}{\lambda}\). Moreover, by Lemma~\ref{lemma:RW4-r1-b} we also have \(\modulo{b'}{-\varepsilon}{\mu}\). Therefore,~\eqref{eq:RW4-r1-local-condition2} holds and (since \(\varepsilon \in \{1,-1\}\)) the right-hand side of \eqref{eq:RW4-r1-local-condition} equals~\(0\). Thus, \(\ell\) is distance magic and \(\tau\) shows that it is self-reverse.
\end{proof}

\begin{figure}[h]
\centering
\begin{tikzpicture}[scale=1.29, rotate=90]

\def\rin{1.4cm}
\def\rout{3cm}

\def\n{24}
\def\a{10}
\def\r{1}

\def\colorA{black!10}
\def\colorB{black!20}

\def\ulabels{-47,-45,-7,-5,-15,-13,-35,-33,-43,-41,-3,-1,-23,-21,-31,-29,-39,-37,-11,-9,-19,-17,-27,-25}
\def\vlabels{37,11,9,19,17,27,25,47,45,7,5,15,13,35,33,43,41,3,1,23,21,31,29,39}

\foreach \ulabel [count=\i from 0] in \ulabels {
    \pgfmathsetmacro{\angle}{360/\n * \i}
    \node[
        draw,
        circle,
        fill=\colorB,
        font=\scriptsize,
        minimum size=15pt,
        inner sep=0.5pt
    ] (A\i) at ({-\angle}:\rout) {\ulabel};
}

\foreach \vlabel [count=\i from 0] in \vlabels {
    \pgfmathsetmacro{\angle}{360/\n * \i}
    \node[
        draw,
        circle,
        fill=\colorA,
        font=\tiny,
        minimum size=10pt,
        inner sep=0.3pt
    ] (B\i) at ({-\angle-75}:\rin) {\vlabel};
}

\foreach \i in {0,...,\numexpr\n-1} {
    \pgfmathtruncatemacro{\ipone}{mod(\i+1,\n)}
    \pgfmathtruncatemacro{\ipr}{mod(\i+\r,\n)}
    \pgfmathtruncatemacro{\ipa}{mod(\i+\a,\n)}

    \draw (A\i) -- (A\ipone);
    \draw (B\i) -- (B\ipr);
    \draw[bend left=35] (A\i) to (B\i);
    \draw[bend left=35] (B\i) to (A\ipa);
}

\end{tikzpicture}
\caption{The graph \(R_{24}(10,1)\) with a self-reverse distance magic labeling from Proposition~\ref{prop:RW4-r1}.}
\end{figure}
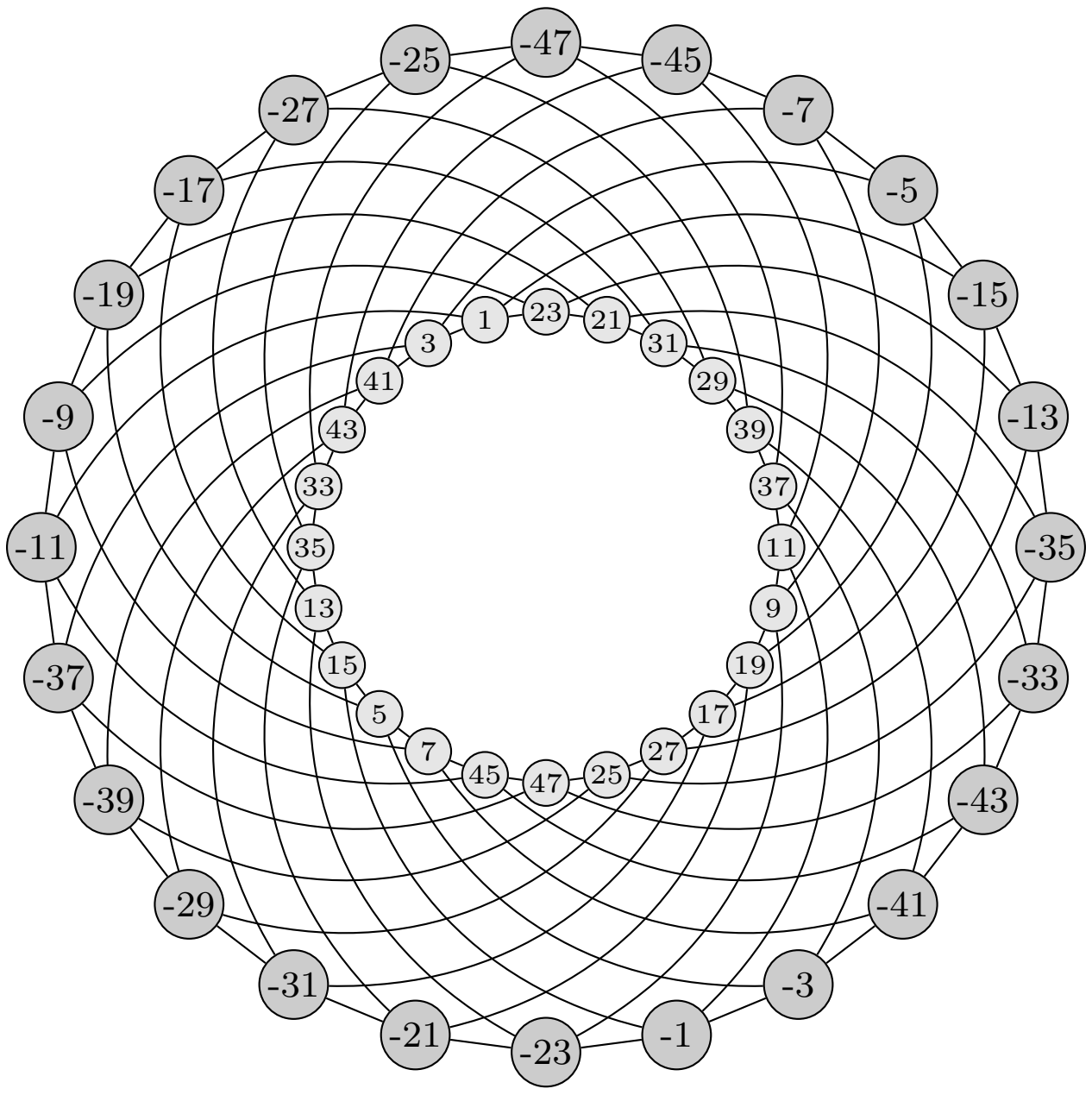

\begin{notation}\label{not:RW4-rm1}
Let \(m>2\) and \(b\) be integers such that \(2\le2b\le m\), \(\modulo{m}{2}{4}\) and \(\modulo{b^2}{1}{m}\). Set \( d_1=\gcd(m,b+1)\), \(d_2=\gcd(m,b-1) \), \(\mu=2d_2\) and \(\lambda=2d_1.\) Finally, let \(\varepsilon\in\{1,-1\}\) be such that \(\modulo{m}{2\varepsilon}{8}\).
\end{notation}

Note that \(b\) is odd, \(\modulo{d_1}{2}{4}\), \(\modulo{d_2}{2}{4}\), \(\gcd(d_1,d_2)=2\) and \(d_1d_2=2m\). Consequently, each element~\(t\) of the subgroup \(\langle 4 \rangle\) of \(\ZZ_{2m}\) can be  uniquely written as \(t=i\mu+j\lambda\), where \(0\le i<d_1/2\) and \(0\le j<d_2/2\). Moreover, \(\modulo{b}{-1}{d_1}\) and \(\modulo{b}{1}{d_2}\). For each \(t\in \langle 4 \rangle\) we have \(\modulo{-b-t}{-b}{4}\), \(\modulo{t+m}{2}{4}\) and \(\modulo{-b-t+m}{2-b}{4}\). In particular, the four elements \( t\), \(-b-t\), \(t+m\) and \(-b-t+m\) give four distinct residues modulo~\(4\). 

It follows that for each \(x\in\ZZ_{2m}\), there is a unique  \(t\in\langle4\rangle\) such that \(x\in\{t,-b-t,t+m,-b-t+m\}\) and there are unique integers \(0\le i<d_1/2\) and \(0\le j<d_2/2\) such that \(t=i\mu+j\lambda\). In this case we will say that the parameters \(t,i,j\) correspond to~\(x\).

\begin{proposition}\label{prop:RW4-rm1}
With reference to Notation~\ref{not:RW4-rm1}, let \(\Gamma=R_{2m}(2b,m-1)\). For each \(x \in \ZZ_{2m}\), let \(t,i,j\) be the parameters corresponding to~\(x\) and define \(\ell(u_x)=\ell_1(x)+\ell_2(x) +\ell_3(x)\), where \(\ell_1(x)=4i\mu-4m+1\), \(\ell_2(x)=16j\) and
\[
\ell_3(x)=
\begin{cases}
0,&\modulo{x}{0}{4},\\
6-2\varepsilon,&\modulo{x}{1}{4},\\
12,&\modulo{x}{2}{4},\\
6+2\varepsilon,&\modulo{x}{3}{4}.
\end{cases}
\]
Finally, for each \(x\in\ZZ_{2m}\) set \(\ell(v_x)=-\ell(u_{(m-1)x-2b})\). Then~\(\ell\) is a self-reverse distance magic labeling of~\(\Gamma\).
\end{proposition}

\begin{proof}
Observe first that for each \(x\in\ZZ_{2m}\),
\[ -4m+1\le \ell(u_x)\le 4\left(\frac{d_1}{2}-1\right)\mu-4m+1+16\left(\frac{d_2}{2}-1\right)+12=8m-8d_2-4m+8d_2-3=4m-3, \]
and \(\modulo{\ell(u_x)}{1}{4}\). Consequently, for each \(x,y\in\ZZ_{2m}\) we have that \(\ell(u_x),\ell(v_y)\in\mathcal I_{4m}\) and \(\ell(u_x)\ne\ell(v_y)\), since the labels of the vertices \(v_y\), \(y \in \ZZ_{2m}\), are congruent to~\(3\) modulo~\(4\).

Set \(r=m-1\) and define \(\tau\colon V(\Gamma)\to V(\Gamma)\) by \(\tau(u_x)=v_{rx-2b}\) and \(\tau(v_x)=u_{rx-2b}\). Since \(\modulo{r^2}{1}{2m}\) and \(\modulo{2br}{-2b}{2m}\), the mapping~\(\tau\) is an involution and hence a bijection. Moreover,~\(\tau\) maps the rim edges to the hub edges (and thus also vice-versa) and preserves the set of the in-spokes. Since it maps the out-spoke \(\{u_x,v_{x-2b}\}\) to the out-spoke \(\{u_{rx},v_{rx-2b}\}\), we have that~\(\tau \in \Aut(\Gamma)\). Since \(\ell(\tau(v))=-\ell(v)\) for all \(v\in V(\Gamma)\), Lemma~\ref{lemma:opposite-weights} implies that it suffices to show that~\(\ell\) is a bijection and that it satisfies the local condition at each \(u_x\), \(x \in \ZZ_{2m}\).

To prove that \(\ell\) is a bijection from~\(V(\Gamma)\) to~\(\mathcal{I}_{4m}\), it suffices to show that \(\ell(u_x)\ne\ell(u_{x'})\) for each pair of distinct \(x, x' \in \ZZ_{2m}\). Suppose that \(\ell(u_x)=\ell(u_{x'})\) for some \(x, x' \in \ZZ_{2m}\), and let \(t,i,j\) and \(t',i',j'\) be the parameters corresponding to~\(x\) and~\(x'\), respectively. Since \(\modulo{\ell_1(y)+\ell_2(y)}{9}{16}\) for each \(y\in\ZZ_{2m}\), the definition of \(\ell_3\) implies that \(\modulo{x}{x'}{4}\). Consequently, \( 4i\mu+16j=4i'\mu+16j'\) and since \(\mu=2d_2\), we obtain \((d_2/2)(i-i')=j'-j\). As \(0\le j,j'<d_2/2\) and \(\modulo{d_2}{2}{4}\), we get \(j=j'\) and consequently \(i=i'\). Thus, \(t=t'\). Since \(\modulo{x}{x'}{4}\) and the four elements \(t,-b-t,t+m,-b-t+m\) have distinct residues modulo~\(4\), it follows that \(x=x'\). This finally proves that~\(\ell\) is a bijection.

We now verify the local condition at the vertices~\(u_x\), \(x \in \ZZ_{2m}\). By definition of~\(\ell\), and since \(\modulo{r(x-2b)-2b}{rx}{2m}\),
\[ \sum_{v\in\Gamma(u_x)}\ell(v)=\ell(u_{x-1})+\ell(u_{x+1})-\ell(u_{rx-2b})-\ell(u_{rx}).\]
We show that the right-hand side is zero by showing that for each \(s \in \{1,2,3\}\), we have that \(\ell_s(x+1)+\ell_s(x-1)=\ell_s(rx) + \ell_s(rx-2b)\). Note that \(\ell_3(y)\) depends only on the residue class of~\(y\) modulo~\(4\) and that \(\ell_3(y) + \ell_3(y+2)=12\) for each \(y \in \ZZ_{2m}\). Thus, \(\modulo{r}{1}{4}\) and \(\modulo{2b}{2}{4}\) imply that
\[\ell_3(rx)+\ell_3(rx-2b)=\ell_3(x)+\ell_3(x+2)=12=\ell_3(x-1)+\ell_3(x+1).\]
It remains to consider \(\ell_1\) and \(\ell_2\). Let \(y \in \ZZ_{2m}\) and let \(t,i,j\) be the parameters corresponding to~\(y\). Since \(\modulo{\lambda}{0}{d_1}\), \(\modulo{\mu}{0}{d_2}\), \(\modulo{b}{-1}{d_1}\), \(\modulo{b}{1}{d_2}\) and \(d_1,d_2\mid m\), we see that~\(y\) is congruent to \(i\mu\) or \(1-i\mu\) modulo~\(d_1\), and to \(j\lambda\) or \(-1-j\lambda\) modulo~\(d_2\). Note that \(i\mu\) and \(j\lambda\) are even, while \(1-i\mu\) and \(-1-j\lambda\) are odd.

Now let \(x,x'\in\ZZ_{2m}\), and let \(t,i,j\) and \(t',i',j'\) be the parameters corresponding to \(x\) and \(x'\), respectively. Suppose \(\modulo{x'}{x}{d_1}\). Then \(x\) and~\(x'\) have the same parity and the above argument shows that in this case \(\modulo{i\mu}{i'\mu}{d_1}\). Since \(\gcd(\mu,d_1)=2\) and \(0\le i,i'<d_1/2\), it follows that \(i=i'\) and thus \(\ell_1(x')=\ell_1(x)\). Similarly, if \(\modulo{x'}{x}{d_2}\), then \(\modulo{j\lambda}{j'\lambda}{d_2}\), implying that \(j=j'\) and thus \(\ell_2(x')=\ell_2(x)\).
Let \(x'' =1-x\) and let \(t'',i'',j''\) be the parameters corresponding to~\(x''\). If~\(x\) is even, then \(\modulo{x}{i\mu}{d_1}\), while \(\modulo{x''}{1-i''\mu}{d_1}\). But \(\modulo{x''=1-x}{1-i\mu}{d_1}\) and so \(i''=i\), showing that \(\ell_1(1-x)=\ell_1(x)\). Since \(1-(1-x)=x\), this shows that \(\ell_1(1-x)=\ell_1(x)\) also in the case that~\(x\) is odd. In a similar way we show that \(\ell_2(-1-x)=\ell_2(x)\) holds for all \(x\in\ZZ_{2m}\). Since \(\modulo{r}{-1}{d_1}\), \(\modulo{r}{-1}{d_2}\), \(\modulo{b}{-1}{d_1}\) and \(\modulo{b}{1}{d_2}\), this finally shows that
\[
\begin{aligned}
\ell_1(rx)&=\ell_1(-x)=\ell_1(1-(-x))=\ell_1(x+1), \\
\ell_1(rx-2b)&=\ell_1(2-x) = \ell_1(1-(2-x))=\ell_1(x-1),\\
\ell_2(rx)&=\ell_2(-x)=\ell_2(-1-(-x))\ell_2(x-1),\\
\ell_2(rx-2b)&=\ell_2(-x-2)=\ell_2(-1-(-x-2))=\ell_2(x+1).
\end{aligned}
\]
Together with the equality for \(\ell_3\), this gives \( \ell(u_{rx})+\ell(u_{rx-2b})=\ell(u_{x-1})+\ell(u_{x+1})\) and hence \(\sum_{v\in\Gamma(u_x)}\ell(v)=0\). Thus, \(\ell\) is distance magic and the automorphism \(\tau\) shows that it is self-reverse.
\end{proof}

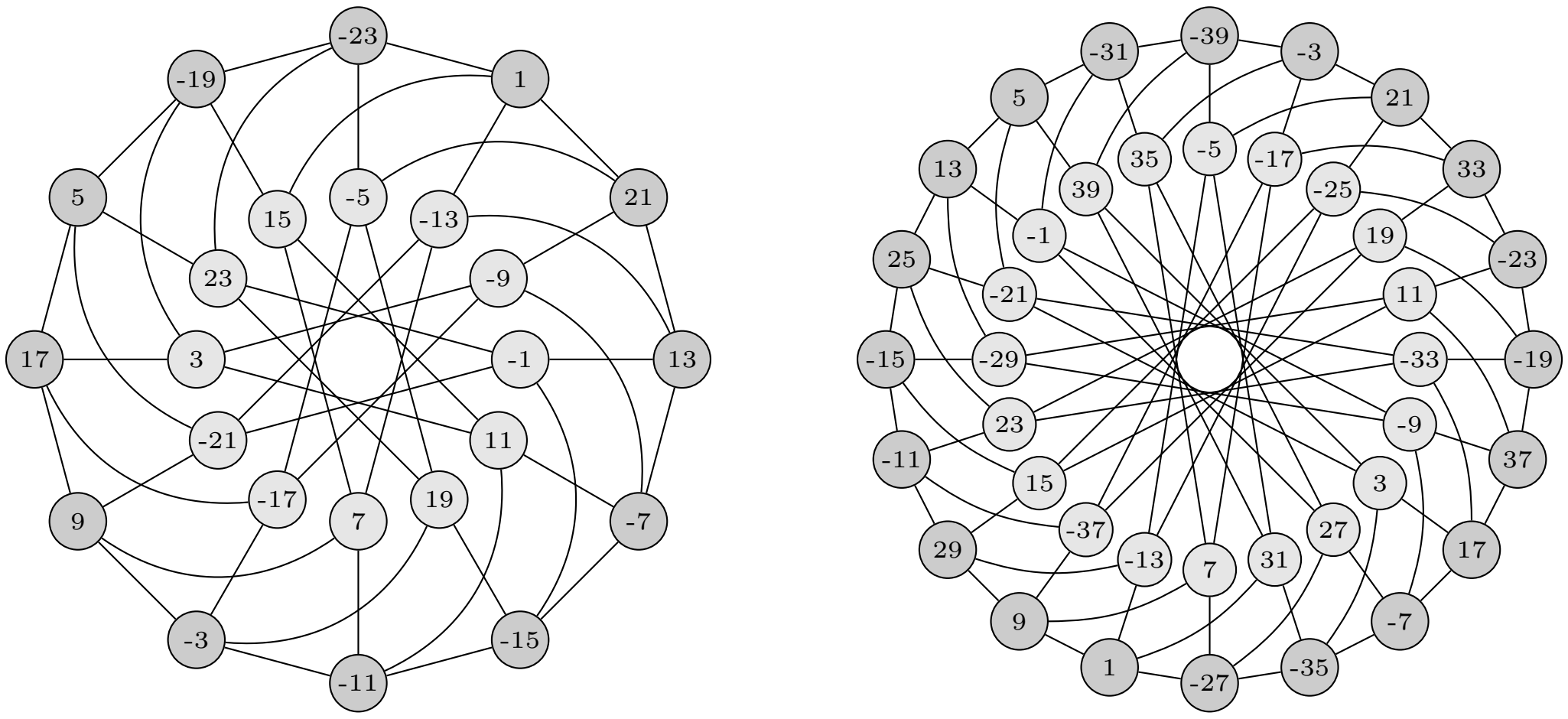
\begin{figure}[h!]
\centering
\begin{tikzpicture}[scale=1.4, rotate=90]

\def\rin{1cm}
\def\rout{2cm}

\def\n{12}
\def\a{2}
\def\r{5}

\def\colorA{black!10}
\def\colorB{black!20}

\def\ulabels{-23,1,21,13,-7,-15,-11,-3,9,17,5,-19}
\def\vlabels{-5,-13,-9,-1,11,19,7,-17,-21,3,23,15}

\foreach \ulabel [count=\i from 0] in \ulabels {

    \pgfmathsetmacro{\angle}{360/\n * \i}
    \node[
        draw,
        circle,
        fill=\colorB,
        font=\tiny,
        minimum size=14pt,
        inner sep=1pt
    ] (A\i) at ({-\angle}:\rout) {\ulabel};
}

\foreach \vlabel [count=\i from 0] in \vlabels {

    \pgfmathsetmacro{\angle}{360/\n * \i}
    \node[
        draw,
        circle,
        fill=\colorA,
        font=\tiny,
        minimum size=14pt,
        inner sep=1pt
    ] (B\i) at ({-\angle}:\rin) {\vlabel};
}

\foreach \i in {0,...,\numexpr\n-1} {

    \pgfmathsetmacro{\ipone}{int(mod(\i+1,\n))}
    \pgfmathsetmacro{\ipr}{int(mod(\i+\r,\n))}
    \pgfmathsetmacro{\ipa}{int(mod(\i+\a,\n))}

    \draw (A\i) to (A\ipone);
    \draw (B\i) to (B\ipr);
    \draw (A\i) to (B\i);
    \draw[bend left=35] (B\i) to (A\ipa);
}

\end{tikzpicture} \hspace{1cm}
\begin{tikzpicture}[scale=1.4, rotate=90]

\def\rin{1.3cm}
\def\rout{2cm}

\def\n{20}
\def\a{2}
\def\r{9}

\def\colorA{black!10}
\def\colorB{black!20}

\def\ulabels{-39,-3,21,33,-23,-19,37,17,-7,-35,-27,1,9,29,-11,-15,25,13,5,-31}
\def\vlabels{-5,-17,-25,19,11,-33,-9,3,27,31,7,-13,-37,15,23,-29,-21,-1,39,35}

\foreach \ulabel [count=\i from 0] in \ulabels {

    \pgfmathsetmacro{\angle}{360/\n * \i}
    \node[
        draw,
        circle,
        fill=\colorB,
        font=\tiny,
        minimum size=14pt,
        inner sep=1pt
    ] (A\i) at ({-\angle}:\rout) {\ulabel};
}

\foreach \vlabel [count=\i from 0] in \vlabels {

    \pgfmathsetmacro{\angle}{360/\n * \i}
    \node[
        draw,
        circle,
        fill=\colorA,
        font=\tiny,
        minimum size=13pt,
        inner sep=1pt
    ] (B\i) at ({-\angle}:\rin) {\vlabel};
}

\foreach \i in {0,...,\numexpr\n-1} {

    \pgfmathsetmacro{\ipone}{int(mod(\i+1,\n))}
    \pgfmathsetmacro{\ipr}{int(mod(\i+\r,\n))}
    \pgfmathsetmacro{\ipa}{int(mod(\i+\a,\n))}

    \draw (A\i) to (A\ipone);
    \draw (B\i) to (B\ipr);
    \draw (A\i) to (B\i);
    \draw[bend left=15] (B\i) to (A\ipa);
}

\end{tikzpicture}

\caption{The graphs \(R_{12}(2,5)\) (on the left) and \(R_{20}(2,9)\) (on the right) with the self-reverse distance magic labeling from Proposition~\ref{prop:RW4-rm1}.}
\end{figure}

\begin{remark}
The (distance magic) graphs \(R_{2m}(2,m-1)\) with \(m>2\) and
\(\modulo{m}{2}{4}\) are circulants. Choose \(\varepsilon\in\{1,-1\}\) such that \(\modulo{m}{2\varepsilon}{8}\) and set \(c=m+\varepsilon\). Let \(\varphi \colon \Cay(\ZZ_{4m};\{\pm1,\pm c\}) \to R_{2m}(2,m-1)\) be the mapping defined by setting, for each~\(i\in\ZZ_{4m}\),
\[
\varphi(i)=
\begin{cases}
u_{\frac{i}{4}(m+4)},&\modulo{i}{0}{4},\\
u_{\frac{i-1}{4}(m+4)+1},&\modulo{i}{1}{4},\\
v_{\frac{i-2}{4}(m+4)+1},&\modulo{i}{2}{4},\\
v_{\frac{i-3}{4}(m+4)+m+2},&\modulo{i}{3}{4},
\end{cases}
\]
where the subscripts are computed modulo~\(2m\). Since \(\gcd(m+4,2m)=2\), the mapping \(\varphi\) is a bijection.  We leave the verification that it is an isomorphism to the reader. Since \(c\) is odd, Proposition~\ref{prop:circulants} provides a self-reverse distance magic labeling of this circulant. Under the isomorphism~\(\varphi\), the labeling of circulants from Proposition~\ref{prop:circulants} coincides with the labeling of Rose window graphs from Proposition~\ref{prop:RW4-rm1} with \(b=1\).
\end{remark}

This completes the classification of distance magic members of the families~\textup{(i)}, \textup{(ii)} and \textup{(iv)} of edge-transitive Rose window graphs.. Moreover, every distance magic graph in these families admits a self-reverse distance magic labeling. For family~\textup{(iii)}, the existence problem remains open for the graphs not excluded by Proposition~\ref{prop:RW3} or by the computation described in Subsection~\ref{subsec:F(iii)}.

Although in this paper we considered only edge-transitive Rose window graphs, the character decomposition used above in fact applies to vertex-transitive Rose window graphs. This suggests that the remaining vertex-transitive cases may be approachable by similar methods. In view of Problem~5.3 from~\cite{MS21}, we therefore conclude with the following problem.

\begin{problem}
Classify all distance magic vertex-transitive Rose window graphs and determine which of them admit self-reverse distance magic labelings.
\end{problem}

The same approach applies more generally to vertex-transitive bicirculants, since they admit a semiregular automorphism with two vertex-orbits (of equal size). This provides additional motivation for Problem~5.4 from~\cite{MS21}, which asks for a classification of tetravalent distance magic bicirculants. More generally, the character description in~\cite[Section~3]{KMMM15} allows a semiregular abelian subgroup with more than two orbits. Its application to distance magic labelings provides another direction for further investigation, although the bicirculants appear to be a natural first next step.

\section*{Acknowledgements and Declarations}

The author is grateful to her supervisor Primo\v z \v Sparl for his helpful suggestion on this work, his guidance throughout the research and his careful reading of the manuscript. \\

\noindent
{\bf Competing interests:} The author has no relevant competing interests to declare. \\

\noindent
{\bf Funding:} The author acknowledges the financial support by the Slovenian Research and Innovation Agency (Young researchers program and research program P1-0285). 

\printbibliography

\end{document}